%% file: main.tex
\documentclass[twocolumn]{autart}
\usepackage{amssymb,amsmath}
\usepackage{graphicx}
\usepackage{caption}
\usepackage{mathtools}
\usepackage{cite}
\usepackage[round]{natbib}
\usepackage[dvipsnames]{xcolor}
\usepackage[colorlinks=true,allcolors=MidnightBlue]{hyperref}
\usepackage{bookmark}
\usepackage{balance}
\allowdisplaybreaks

\edef\endfrontmatter{
    \unexpanded\expandafter{\endfrontmatter}
    \noexpand\endNoHyper 
}

\DeclareMathOperator{\sign}{sign}
\DeclareMathOperator{\acot}{arccot}
\DeclarePairedDelimiter\abs{\lvert}{\rvert}
\DeclareMathOperator{\Real}{Re}
\DeclareMathOperator{\Img}{Im}
\DeclareMathOperator{\Rhp}{\text{RHP}}

\newcommand{\dd}{\mathop{}\!\mathrm{d}}
\newcommand{\dv}[2]{\frac{\dd #1}{\dd #2}}
\newcommand{\pdv}[2]{\frac{\partial #1}{\partial #2}}

\newcommand{\rmj}{\mathrm{j}}
\newcommand{\rmz}{\mathrm{z}}
\newcommand{\rmp}{\mathrm{p}}
\newcommand{\rms}{\mathrm{s}}
\newcommand{\rma}{\mathrm{a}}
\newcommand{\rmb}{\mathrm{b}}
\newcommand{\rmc}{\mathrm{c}}

\newcommand{\bbR}{\mathbb{R}}
\newcommand{\calM}{\mathcal{M}}
\newcommand{\calV}{\mathcal{V}}
\newcommand{\calC}{\mathcal{C}}
\newcommand{\rmO}{\mathrm{O}}

\newcommand{\ttZ}{\mathtt{Z}}
\newcommand{\ttS}{\mathtt{S}}
\newcommand{\ttP}{\mathtt{P}}
\newcommand{\ttQ}{\mathtt{Q}}
\newcommand{\ttF}{\mathtt{F}}

\newtheorem{thmcounter}{Theorem}[section]
\newtheorem{theorem}[thmcounter]{Theorem}

\newtheorem{propcounter}{Proposition}[section]
\newtheorem{proposition}[propcounter]{Proposition}
\newtheorem{lemma}[propcounter]{Lemma}

\newtheorem{definition}{Definition}[section]
\newtheorem{remark}{Remark}[section]
\newtheorem{corollary}{Corollary}[section]

\newenvironment{problem}
    {\begin{trivlist}\item[\hskip\labelsep\textbf{Problem.}]\itshape}
    {\end{trivlist}}
\newenvironment{known}
    {\begin{trivlist}\item[\hskip\labelsep\textbf{Known result.}]\itshape}
    {\end{trivlist}}
\renewenvironment{pf}{\noindent\textbf{Proof.}}{\qed}

\begin{document}

\begin{frontmatter}
\title{\mbox{Stability dichotomy of emergence-oriented circular formation\thanksref{footnoteinfo}}}

\thanks[footnoteinfo]{This work was partially supported by the Wallenberg AI, Autonomous Systems and Software Program (WASP) funded by the Knut and Alice Wallenberg Foundation.}

\author{Zhaozhan Yao}\ead{zhaozhan@kth.se},
\author{Yuhua Yao}\ead{yuhuay@kth.se},
\author[cor]{Xiaoming Hu}\ead{hu@kth.se}

\corauth[cor]{Corresponding author}
\address{Department of Mathematics, KTH Royal Institute of Technology, Stockholm 100 44, Sweden}

\begin{abstract}
Classical controllers for the cyclic pursuit of unicycle agents often yield highly structured equilibrium formations corresponding to generalized regular polygons, whose symmetry facilitates stability analysis. The emergence-oriented controller considered herein admits even non-symmetric equilibrium formations, for which the spatial ordering of the agents constitutes an additional structural feature. For this controller, the manifold of regular (order-consistent) formations is known to be locally asymptotically stable, whereas stability of irregular (order-inconsistent) formations has remained unstudied. We prove that every irregular formation is unstable by analyzing the associated characteristic polynomial and establishing the existence of unstable roots. This result completes the stability classification of regular and irregular formations and implies that, for distinguishable agents, any spatial ordering can be stably realized only when it is configured as the underlying pursuit order.
\end{abstract}
          

\end{frontmatter}
\thispagestyle{plain}

\section{Introduction}
Circular formation of unicycle agents is an enduring research topic, in which the unicycle model is specifically adopted to describe the kinematics of autonomous vehicles subject to nonholonomic constraints. The control objective is to steer the agents to move along a common circle at an identical angular speed, thereby achieving a circular formation. In this context, most existing studies~\citep{yu2018distributed,xie2025circular,zheng2015distributed,miao2017cooperative,sen2019circumnavigation,shi2021distributed,sepulchre2007stabilization,sepulchre2008stabilization} focus on stabilizing a desired circular formation with a pre-assigned center, radius, and/or inter-agent spacing, which are global information. This trend is largely motivated by their direct applications in the circumnavigation of stationary or moving targets, also referred to as target enclosing~\citep{ranjan2024self} or target fencing~\citep{zhao2024cooperative}. Unlike the previous studies that are tailored to the circumnavigation task, both early studies~\citep{marshall2004formations,marshall2006pursuit,zheng2009ring} and \cite{yao2027emergence} approach circular formations from an emergence perspective. The primary interest is to understand how simple local rules give rise to complex emergent behaviors. Since the control objective does not prescribe any geometric features, no global information is required.
\\
While these approaches are commonly dependent on the cyclic pursuit scheme, \cite{yao2027emergence} achieve typically non-uniform circular formations, whereas \cite{marshall2004formations,marshall2006pursuit,zheng2009ring} can only yield uniform ones. Despite this fundamental difference, both lines of stability analysis are based on local linearization due to the complexity of such emergent behaviors, which arise from purely local interactions without using any global measurements. Note that while~\cite{sepulchre2007stabilization} also achieve typically non-uniform circular formations and even guarantees global convergence, this is realized over complete graphs using global measurements as well as a pre-assigned radius. Consequently, our further discussion focuses on \cite{marshall2004formations,marshall2006pursuit,zheng2009ring} and \cite{yao2027emergence}, both of which depend on the cyclic-pursuit scheme and use only local measurements in controller design.
\\
In these earlier studies, each uniform circular formation is indeed a generalized regular polygon, whose symmetry facilitates the associated stability analysis. However, this pleasing symmetry disappears in~\cite{yao2027emergence} due to the generalization from uniform to typically non-uniform circular formations. Moreover, none of these formations can be asymptotically stable since their associated equilibria are non-isolated. Therefore, it is not feasible to carry over the analytical framework developed in those earlier studies to~\cite{yao2027emergence}. Instead, since the collection of all circular formations constitute a manifold of equilibria, \cite{yao2027emergence} aim at studying the local asymptotic stability of each of its connected components. In addition to this fundamental shift in stability notions, the spatial ordering of the agents in the direction of rotation (counterclockwise or clockwise) constitutes an additional structural feature. Accordingly, a structural classification is introduced: a formation is classified as regular if the spatial ordering is consistent with the cyclic-pursuit order, and irregular otherwise. In particular, the manifold of regular formations in either direction of rotation is a connected component. Finally, under a specific control gain, it is established that this manifold is locally asymptotically stable, which means that a perturbed regular formation, while not necessarily returning to the exact original formation, will converge to this manifold, thereby preserving regularity in terms of spatial ordering. However, stability of irregular formations has remained unstudied.
\\
Under the same control gain, we prove that every irregular formation is unstable. For the associated characteristic polynomial, we reveal how those roots in the right half-plane (RHP) arise. In essence, we establish that as irregularity intensifies (quantified by an increasing integer $\rmp$), the pair $\pm\rmj2$ serves as a covert valve, sequentially funneling roots from the left half-plane (LHP) into the RHP. Whenever $\rmp$ is fixed, the possibility of these roots returning to the LHP is mathematically precluded. Even in the worst-case scenario where some of these roots land on the imaginary axis, at least one root remains trapped in the RHP. With these findings, we establish a stability dichotomy between regular and irregular formations, albeit under a specific control gain. A practical insight is thus provided when applying this emergence-oriented approach to distinguishable agents: the spatial ordering of the resulting formation is invariably consistent with the cyclic-pursuit order. Conversely, any spatial ordering can be stably realized only when it is configured as the underlying pursuit order.
\\
The rest of the paper is organized as follows. In section~\ref{sec-problem}, we present the preliminaries and problem formulation. In section~\ref{sec-main}, we establish the main results. In section~\ref{sec-sim}, we present numerical simulations. Finally, section~\ref{sec-conclusion} concludes the paper.

\section{Preliminaries and problem formulation}\label{sec-problem}
Consider a cyclic pursuit of unicycle agents, where agent $i\in\calV\coloneqq\{1,2,\ldots,n\}$ pursues $i+1$ modulo $n$. Each agent has the following dynamics: 
\begin{align*}
    \begin{bmatrix}
        \dot{x}_i \\ \dot{y}_i \\ \dot{\theta}_i
    \end{bmatrix} = \begin{bmatrix}
        \cos{\theta_i} & 0 \\ \sin{\theta_i} & 0 \\ 0 & 1
    \end{bmatrix}\begin{bmatrix}
        v \\ \omega_i
    \end{bmatrix},
\end{align*}
where $v>0$ is a constant forward speed, $z_i= [x_i,y_i]^\top\in\bbR^2$ the position of agent $i$, $\theta_i\in\bbR$ the heading, and $\omega_i\in\bbR$ the angular speed. Only local measurements $\xi_i=\left[\rho_i,\alpha_i,\beta_i\right]^\top$ can be employed to design the angular speed, where $\rho_i$ denotes the distance between $i$ and $i+1$, $\alpha_i$ the bearing angle from $i$ to $i+1$, and $\beta_i\coloneqq\theta_i-\theta_{i+1}-\pi$. These angles are restricted to the interval $[-\pi,\pi)$ without loss of any generality. Besides, it is assumed that $\rho_i>0$.  
\\
The motion equations of these relative coordinates read:
\begin{subequations}\label{eq-closed-loop-syst}\begin{align}
    \dot{\rho_i} &= -v\left(\cos{\alpha_i}+\cos{(\alpha_i+\beta_i)}\right), \\
    \dot{\alpha_i} &= \frac{v}{\rho_i}\left(\sin{\alpha_i}+\sin{(\alpha_i+\beta_i)}\right) - \omega_i, \\
    \dot{\beta}_i &= \omega_i - \omega_{i+1}.
\end{align}\end{subequations}
Let $\xi=\left[\xi_1^\top,\xi_2^\top,\ldots,\xi_n^\top\right]^\top$ be the full system state, and denote by $\dot{\xi}=\hat{f}(\xi)$ the full system. When employing the controllers of~\cite{marshall2004formations,marshall2006pursuit,zheng2009ring}, only those uniform circular formations can serve as equilibria.
In contrast, when employing the controller of~\cite{yao2027emergence} with a non-zero control gain $k\neq0$:
\begin{align}
    \omega_i = \frac{2v}{\rho_i} \sin{\alpha_i} + \frac{k}{\rho_i} \left(\cos{\alpha_i}+\cos{(\alpha_i+\beta_i)}\right),
\end{align}
any circular formation qualifies as an equilibrium, even those with a non-uniform inter-agent spacing. 
For these circular formations, a structural classification can be introduced.
\begin{definition}
    A circular formation is termed regular if the spatial ordering of the agents in the direction of rotation is consistent with the cyclic-pursuit order, and irregular otherwise.
\end{definition}
Mathematically, the collection of all circular formations is characterized by 
\begin{equation}\begin{aligned}
    \calC \coloneqq \big\{
    \xi\in\calM: \;& 2\alpha_i+\beta_i = \pi~\text{mod}~2\pi~\text{and} \\
    \;& \exists \rms \neq0 ~\text{s.t.}~ {\sin{\alpha}}_i/{\rho_i} = \rms, ~\forall i\in\calV
    \big\},
\end{aligned}\end{equation}
which constitutes a manifold of equilibria for the full system. Note that $\calM$ is a $(3n-3)$-dimensional manifold that is invariant under $\hat{f}$; refer to~\cite{marshall2004formations} for its explicit formulation. 
Each $\bar{\xi}\in\calC$ corresponds to a particular circular formation, with all agents moving along a common circle at an identical angular speed $\bar{\omega} = 2v\rms$, where $\rms>0$ (resp. $\rms<0$) corresponds to counterclockwise (resp. clockwise) rotation. The inter-agent spacing is captured by $\bar{\alpha} \coloneqq \left\{\bar{\alpha}_i\right\}_{i=1}^n$, where $\bar{\alpha}_i\in(0,\pi)$ (resp. $\bar{\alpha}_i\in(-\pi,0)$) for all $i\in\calV$ when $\rms>0$ (resp. $\rms<0$). Finally, it is established in~\cite{yao2027emergence} that whether the circular formation is regular can be determined from $\sum_{i=1}^n {\bar{\alpha}_i}$, which is a non-zero multiple of $\pi$.
\begin{proposition}\label{thm-alpha-sum}
    It holds for any $\bar{\xi}\in\calC$ that $\sum_{i=1}^n {\bar{\alpha}_i} = \pm\rmp\pi$, where $\rmp\in\{1,2,\ldots,n-1\}$. The corresponding circular formation is regular when $\rmp=1$, and irregular otherwise.
\end{proposition}
Since the equilibria are non-isolated, none of them can be asymptotically stable. Consequently, while instability can be studied for individual equilibria, local asymptotic stability is meaningful only for connected components. By Proposition~\ref{thm-alpha-sum}, the collection of all $\bar{\xi}\in\calC$ that share the same value of $\rmp$ forms a connected component, which we denote by $\calC^*$.
\\
Consider the linear system $\dot{\tilde{\xi}}=\hat{A}\tilde{\xi}$ with $\tilde{\xi}=\xi-\bar{\xi}$, which can be derived by linearizing $\dot{\xi}=\hat{f}(\xi)$ about any $\bar{\xi}\in\calC$. A sufficient condition is then derived in~\cite{yao2027emergence} to determine stability and instability. 
\begin{proposition}\label{thm-stable-condition}
    (i) The matrix $\hat{A}$ has $n+1$ zero eigenvalues and a pair of purely imaginary eigenvalues $\pm\rmj2v\rms$ for any $\bar{\xi}\in\calC$. Any $\calC^*\subset\calC$ is locally asymptotically stable if, for all $\bar{\xi}\in\calC^*$, the remaining $2n-3$ eigenvalues lie in the LHP. (ii) Any $\bar{\xi}\in\calC$ is unstable if $\hat{A}$ has at least one eigenvalue lying in the RHP.
\end{proposition}
In particular, the manifold of regular formations in either direction of rotation is a connected component. Eventually, the following result is derived in~\cite{yao2027emergence}.
\begin{known}
    The manifold of regular formations in counterclockwise (resp. clockwise) direction is locally asymptotically stable when $k=-2v$ (resp. $k=2v$).
\end{known}
With these preliminaries in place, we are now positioned to formulate the problem considered in this paper.
\begin{problem}
    To establish that all irregular formations in counterclockwise (resp. clockwise) direction are unstable when $k=-2v$ (resp. $k=2v$).
\end{problem}

\section{Irregular formations are unstable}\label{sec-main}
Mathematically, if we choose $k=-2v\sign{(\rms)}$ and define
\begin{equation}
    \calC^- \coloneqq \left\{\bar{\xi}\in\calC : k\sign{(\rms)}<0\right\},
\end{equation}
where $\rms>0$ (resp. $\rms<0$) corresponds to counterclockwise (resp. clockwise) rotation, then the known result is mathematically equivalent to saying that 
\begin{equation}
    \calC_{\rm reg}^- \coloneqq \left\{ \bar{\xi}\in\calC^- : \rmp=1 \right\}
\end{equation}
is locally asymptotically stable for $k=-2v\sign{(\rms)}$, and the given problem is to prove that every
\begin{equation}
    \bar{\xi} \in \calC^-\setminus\calC_{\rm reg}^-
    = \left\{ \bar{\xi}\in\calC^- : \rmp\geq2 \right\}
\end{equation}
is unstable for $k=-2v\sign{(\rms)}$.  
\\
Indeed, whether verifying the fact or resolving the problem, we should ascertain the distribution of the remaining $2n-3$ eigenvalues of $\hat{A}$ across all relevant equilibria. To facilitate this, \cite{yao2027emergence} demonstrate that $\hat{A}$ can be transformed via a change of coordinates into block lower triangular form
$\begin{bmatrix}
    \hat{A}_{R} & 0_{2n\times n} \\ * & 0_{n\times n} 
\end{bmatrix}$. In terms of stability analysis, $\hat{A}$ and $\hat{A}_R/|\rms|$ are equivalent. Therefore, the object of study can be shifted from $\hat{A}$ to $\hat{A}_R/|\rms|$, whose characteristic polynomial associated with $\bar{\xi}\in\calC^-$ and $k=-2v\sign{(\rms)}$ (where $v=1$ without loss of generality) is given by
\begin{subequations}\label{eq-implicit-poly}\begin{eqnarray}
    \chi_{\bar{\xi}}(\lambda) &\coloneqq& \prod_{i=1}^n {\left( \lambda^2+2\rmz_i\lambda+2\rmz_i^2 \right)} 
    - \prod_{i=1}^{n} {\left(2\rmz_i^2-2\lambda\right)}, \\
    \rmz_i &=& 1+\cot{|\bar{\alpha}_i|}, \quad \text{all}~\bar{\alpha}_i~\text{in}~(0,\pi)~\text{or}~(-\pi,0), \\
    \sum_{i=1}^n {\bar{\alpha}_i} &=& \pm\rmp\pi, \quad \rmp\in\{1,2,\ldots,n-1\}.
\end{eqnarray}\end{subequations}
By Proposition~\ref{thm-stable-condition}, this polynomial has roots $\{0, \pm\rmj2\}$. Eventually, the known result is established by verifying that for every $\bar{\xi} \in \calC_{\rm reg}^-$, the remaining $2n-3$ roots of~\eqref{eq-implicit-poly} lie in the LHP. 
\\
Along these lines, the given problem can be addressed by establishing that for every $\bar{\xi} \in \calC^-\setminus\calC_{\rm reg}^-$, \eqref{eq-implicit-poly} has at least one root lying in the RHP. While~\eqref{eq-implicit-poly} is originally investigated under an integer $\rmp\in\{1,2,\ldots,n-1\}$, we relax this discrete setting by introducing a continuous parameter $\rmp\in[1,n-1]$. Besides, due to the fact that $\rmz_i=1+\cot|\bar{\alpha}_i|$, the analysis can be restricted to the counterclockwise case without loss of generality. Therefore, we derive a generalized polynomial parameterized by $\alpha\coloneqq\left\{\alpha_i\right\}_{i=1}^n$ with $\rmp\in[1,n-1]$:
\begin{subequations}\label{eq-general-poly}\begin{eqnarray}
    \chi(\lambda, \alpha) &\coloneqq& \prod_{i=1}^n {\left( \lambda^2+2\rmz_i\lambda+2\rmz_i^2 \right)} 
    - \prod_{i=1}^n {\left( 2\rmz_i^2-2\lambda \right)}, \\
    \rmz_i &\coloneqq& 1+\cot\alpha_i,\quad \alpha_i\in(0,\pi), \\
    \sum_{i=1}^n{\alpha_i} &=& \rmp\pi,\quad \rmp\in[1,n-1].
\end{eqnarray}\end{subequations}
In the following, we establish a set of auxiliary results to support the main result. Readers may skip these results and advance directly to Theorem~\ref{thm-unstable} on a first reading.

\subsection{Auxiliary results}
This part is devoted to a comprehensive analysis of~\eqref{eq-general-poly}. To streamline the presentation, the proofs are relegated to the appendix. 

The following two lemmas were identified for the polynomial~\eqref{eq-implicit-poly} in~\cite{yao2027emergence}. However, the mathematical derivations were omitted. To bridge this gap, we analyze its generalized counterpart~\eqref{eq-general-poly}, providing a proof sketch for Lemma~\ref{thm-negeigen} alongside a formal proof for Lemma~\ref{thm-no-other-roots}.
\begin{lemma}\label{thm-negeigen}
    Given that all $\alpha_i=\frac{\pi}{n}$, with the exception of $\{0,\pm\rmj2\}$, the remaining $2n-3$ roots of~\eqref{eq-general-poly} lie in the LHP. 
\end{lemma}

\begin{lemma}\label{thm-no-other-roots}
    The polynomial~\eqref{eq-general-poly} admits no roots on the imaginary axis other than the potential roots $\{0, \pm\rmj2\}$.
\end{lemma}

Then, as demonstrated below, whether $\lambda=\pm\rmj2$ constitute roots depends on whether $\rmp$ takes an integer value.
\begin{proposition}\label{thm-pmj2}
    $\lambda=\pm\rmj2$ are roots if and only if $\rmp$ takes an integer value, in which case $\lambda=\pm\rmj2$ are simple roots. Moreover, $\Real{\left.\dv{\lambda}{\rmp}\right|_{\lambda=\pm\rmj2}}>0$.
\end{proposition}

In contrast to $\lambda=\pm\rmj2$, it is evident by inspection that $\lambda=0$ is always a root, independent of both the underlying parameters and whether $\rmp$ takes an integer value. Besides, its multiplicity is greater than one under certain conditions. Denote by $\mu(0)$ the multiplicity of $\lambda=0$. 
\begin{proposition}\label{thm-multi-zero}
    $\lambda=0$ is always a root. For $\rmp=1$, it holds that $\mu(0)=1$. For $\rmp>1$, it holds that
        \begin{align*}
            \mu(0) = \begin{cases}
            2, & \text{if}~\text{all}~\rmz_i\neq0~\text{and}~\sum_{i=1}^n{\frac{\rmz_i+1}{\rmz_i^2}}=0; \\
            m, & \text{if}~m\geq2~\text{entries~of}~\{\rmz_i\}_{i=1}^n ~\text{are~zero}; \\
            1, & \text{otherwise}.
        \end{cases}\end{align*}
\end{proposition}
Because both exceptional scenarios are mathematically precluded, $\mu(0)$ is identically one for $\rmp=1$. On the other hand, since $\rmz_i=0\Leftrightarrow\alpha_i=\frac{3}{4}\pi$, the presence of zero parameters necessitates that $m\cdot\frac{3}{4}\pi\leq\sum_{i=1}^n{\alpha_i}=\rmp\pi$. This imposes a capacity constraint $m\leq\left\lfloor\frac{4}{3}\rmp\right\rfloor$, with equality attained if and only if $m=n=\frac{4}{3}\rmp$, where $\lfloor\cdot\rfloor$ represents the floor function. 

We proceed to analyze its bifurcation due to sufficiently small perturbations on the underlying parameters. This analysis, in turn, characterizes how the roots in a neighborhood of the origin coalesce to form a multiple root as the underlying parameters evolve.

For the first scenario where all $\rmz_i\neq0$ and $\sum_{i=1}^n{\frac{\rmz_i+1}{\rmz_i^2}}=0$, consider a sufficiently small perturbation $\epsilon$, with the implicit understanding that any sufficiently small quantity is strictly non-zero. In this case, exactly one root must bifurcate from the original double root $\lambda=0$.
\begin{proposition}\label{thm-wormhole}
    Assume that all $\rmz_i$ are bounded away from zero and $\sum_{i=1}^n{\frac{\rmz_i+1}{\rmz_i^2}}=\epsilon$. Then, the bifurcating root is a real root given by
    \begin{align}\label{eq-wormhole}
        \lambda(\epsilon) = -\frac{2\epsilon}{\sum_{i=1}^n{\rmz_i^{-4}}} 
        + \rmO(\epsilon^2).
    \end{align}
\end{proposition}
The sign of $\epsilon$ determines whether $\lambda(\epsilon)$ is positive or negative since $\sum_{i=1}^n{\rmz_i^{-4}}>0$. This result indicates that as the underlying parameters transit across the hypersurface defined by $\sum_{i=1}^n{\frac{\rmz_i+1}{\rmz_i^2}}=0$ with all $\rmz_i\neq0$, a real root crosses the origin along the real axis.

For the second scenario where $m\geq2$ entries of $\{\rmz_i\}_{i=1}^n$ are zero, consider introducing sufficiently small perturbations to these zero entries. In this case, exactly $m-1$ roots must bifurcate from the original $m$-fold root $\lambda=0$.
\begin{proposition}\label{thm-border}
    Assume without loss of generality that $\rmz_i$ is sufficiently small for $i\in\{1,2,\ldots,m\}$, while the remaining entries are bounded away from zero. Then, the $m-1$ bifurcating roots lie in the RHP.
\end{proposition}
This result indicates that as the underlying parameters approach zero, the roots in the RHP coalesce to form a multiple root; whereas when they deviate from zero, the roots are forced back into the RHP. 

Finally, we present several special case studies that allow us to further characterize the bifurcating roots. We find these results to be interesting in their own right.

\begin{corollary}\label{cor-border-1}
    Specializing Proposition~\ref{thm-border} to $\rmz_i=\epsilon$ for $i\in\{1,2,\ldots,m\}$, the $m-1$ bifurcating roots are given by
    \begin{align*}
        \lambda_i = \epsilon^2\left(1-e^{\rmj2\pi\left(i-1\right)/m}\right) + \rmO(\epsilon^3),
        \quad i\in\{2,3,\ldots,m\}.
    \end{align*} 
\end{corollary}
If we neglect the higher-order terms $\rmO(\epsilon^3)$, then the unified expression for the simple root $\lambda_1=0$ and these bifurcating roots can be derived as
\begin{align}\label{eq-border-1}
    \lambda_i=\epsilon^2\left(1-e^{\rmj2\pi\left(i-1\right)/m}\right), \quad i\in\{1.2,\ldots,m\}.
\end{align}
Therefore, the roots are uniformly distributed on a circle of radius $\epsilon^2$ centered at $\epsilon^2$. Specifically, they are anchored exactly at the origin and spaced by an angular interval of $\frac{2\pi}{m}$.

Consider introducing sufficiently small perturbations to only a subset of the zero entries. Let $s$ be the number of entries that remain zero, where $1\leq s\leq m$. In this case, only $m-s$ roots bifurcate from the original $m$-fold root $\lambda=0$. Besides, these bifurcating roots decouple at the leading order. Furthermore, assume that $q$ of these vanishing entries are identical, where $2\leq q\leq m-s$. Then, the corresponding roots get coupled at an infinitesimal scale $\epsilon^{\frac{2s}{q}+2}$. 
\begin{corollary}\label{cor-border-2}
    Assume without loss of generality that $\rmz_i = \epsilon_i\sim\epsilon$ for $i\in\{1,2,\ldots,m-s\}$ and $\rmz_i=0$ for $i\in\{m-s+1,\ldots,m\}$, while the remaining entries are bounded away from zero. Then, the $m-s$ bifurcating roots are given by
    \begin{align}\label{eq-border-2}
        \lambda_i = \epsilon_i^2 + \rmO(\epsilon^{2s+2}),
        \quad i\in\{1,2,\ldots,m-s\}.
    \end{align}
\end{corollary}
\begin{corollary}\label{cor-border-3}
    Continuing from Corollary~\ref{cor-border-2}, assume without loss of generality that  $\epsilon_i=\hat{\epsilon}$ for $i\in\{1,2,\ldots,q\}$. Then, the corresponding roots are further given by:
    \begin{subequations}\label{eq-border-3}\begin{align}
        \lambda_i &= \hat{\epsilon}^2 + \sigma_i\hat{\epsilon}^{\frac{2s}{q}+2} + \rmO(\epsilon^{\frac{2s}{q}+3}), \\
        \sigma_i &= e^{\rmj2\pi\left(i-1\right)/q}
        \left[ \frac{(-1)^{s+q}}{2^s} 
        \prod_{j=q+1}^{m-s} {\frac{\epsilon_j^2}{\epsilon_j^2-\hat{\epsilon}^2}}
        \right]^{\frac{1}{q}},
    \end{align}\end{subequations}
    where the product term evaluates to $1$ when $q=m-s$.
\end{corollary}

\subsection{Main result}
In this part, we establish the instability of irregular formations. Meanwhile, the intermediate derivations omitted in~\cite{yao2027emergence} have now been formally elaborated in Lemmas~\ref{thm-negeigen} and \ref{thm-no-other-roots}, along with the relevant statements in Propositions~\ref{thm-pmj2} and \ref{thm-multi-zero}, thereby providing the full details of the proof of the stability of regular formations.
\begin{theorem}\label{thm-unstable}
    All irregular formations in counterclockwise (resp. clockwise) direction are unstable when $k=-2v$ (resp. $k=2v$).
\end{theorem}

\begin{remark}
    This result completes the stability classification of regular and irregular formations. Although this result is limited to a specific control gain, numerical simulations suggest that this classification remains valid for various other control gains. Indeed, this classification is evidenced by its manifestation in~\cite{marshall2006pursuit,zheng2009ring}.
\end{remark}

\input{proofs/thm-unstable}

\input{figures/full}
\section{Numerical simulations}\label{sec-sim}
In this section, the simulation of~\eqref{eq-general-poly} under different parameter configurations is presented to validate the theoretical results. 
\\
We begin with the mechanism of sequential imaginary-axis crossings governed by the continuous parameter $\rmp$. Two illustrative examples are provided using $n=4$. 
\\
First, consider $\alpha_i=\frac{8}{\pi}$ for $i\in\{1,2,3\}$, while $\alpha_4$ sweeps from $\frac{\pi}{6}$ to $\frac{5\pi}{6}$ in increments of $10^{-3}$. The corresponding root locus is simulated. It is illustrated in Fig.~\ref{fig-funnel} that as $\rmp$ increases (driven by the increase in $\alpha_4$), a pair of complex conjugate roots originating from the LHP gradually migrates toward the imaginary axis, arriving at $\pm\rmj2$ precisely when $\rmp=1$ and entering the RHP as $\rmp$ continues to increase. 
\\
Second, consider $\alpha_i=\frac{\rmp\pi}{4}$ for $i\in\{1,2,3,4\}$, where $\rmp$ sweeps from $0.5$ to $3.5$ in increments of $10^{-3}$. The corresponding root locus is presented in Fig.~\ref{fig-locus}. Since $\rmp$ is initially smaller than one, all roots excluding the simple root $\lambda=0$ are located in the LHP. As $\rmp$ increases, a total of three pairs of complex conjugate roots sequentially enter the RHP. Then, it is precisely when $\rmp$ equals to $3$ that three roots in the RHP coalesce at the origin to form a multiple root. However, upon any deviation of $\rmp$ from this critical value, the roots are forced back into the RHP. Finally, as $\rmp$ continues to increase, the inherent real root transits onto the positive real axis, leaving the LHP completely without roots. 
\\
Now we turn to the bifurcation of the $m$-fold root $\lambda=0$ due to sufficiently small perturbations. We choose $n=7$ and $m=5$. The following parameter configurations are selected for $\{\rmz_i\}_{i=1}^7$: 
\begin{align*}
    \text{(i)} &~
    \{0.01,0.015,0.02,0.025,0.03,1+\sqrt{3},1\}; \\
    \text{(ii)} &~
    \{0.01,0.01,0.01,0.01,0.01,1+\sqrt{3},1\}; \\
    \text{(iii)} &~
    \{0.01,0.015,0.02,0.03,0,1+\sqrt{3},1\}; \\
    \text{(iv)} &~
    \{0.01,0.01,0.01,0.02,0,1+\sqrt{3},1\}.
\end{align*}
The first five entries are sufficiently small relative to the remaining two, thereby inducing the $5$-fold root $\lambda=0$ to bifurcate into different roots. 
The corresponding results are shown in Fig.~\ref{fig-border}, where the panels from left to right correspond to scenarios (i)--(iv), respectively. For visual clarity, the plots are zoomed in on a neighborhood of the origin. The roots lying far outside this region are excluded from the visualization. In case (i), since the vanishing entries are distinct, the bifurcating roots are coupled. In case (ii), since the vanishing entries are identical of $10^{-2}$, the bifurcating roots exhibits an approximately uniform circular distribution, thereby validating~\eqref{eq-border-1}. A gray circle of radius $10^{-4}$ centered at $10^{-4}$ is shown as a visual reference. In case (iii), due to the presence of a zero entry, the bifurcating roots are decoupled at the leading order, with each being localized near $\epsilon_i^2$ on the real axis, thereby validating~\eqref{eq-border-2}. In case (iv), the bifurcating roots associated with the three identical vanishing entries of $10^{-2}$ get coupled at an infinitesimal scale, exhibiting an approximately uniform circular distribution. Again, a gray circle centered at $10^{-4}$ is shown as a visual reference. The radius is computed according to~\eqref{eq-border-3}, which closely aligns with the coupled roots. 

\section{Conclusion}\label{sec-conclusion}
In this paper, we established the stability dichotomy of emergence-oriented circular formation under a specific control gain. We revealed how regularity guarantees stability whereas irregularity induces instability. We conjecture that the intricate spectral phenomena uncovered herein persist across various other control gains. If so, our proof idea could be leveraged to investigate the general case. On the other hand, it is established in~\cite{yao2027emergence} that this emergence-oriented approach can be extended to general graphs under mild connectivity conditions. In this case, how the underlying interaction topology governs stability of different spatial orderings could be more intricate to unravel, if such governance exists. This raises a profound question for future research. 

\medskip
\appendix{\bf Appendix}

\section{Proof of Lemma~\ref{thm-negeigen}}\label{app-negeigen}
\input{proofs/thm-negeigen}

\section{Proof of Lemma~\ref{thm-no-other-roots}}\label{app-no-other-roots}
\input{proofs/thm-no-other-roots}

\section{Proof of Proposition~\ref{thm-pmj2}}\label{app-pmj2}
\input{proofs/thm-pmj2}

\section{Proof of Proposition~\ref{thm-multi-zero}}\label{app-multi-zero}
\input{proofs/thm-multi-zero-full}

\section{Proof of Proposition~\ref{thm-wormhole}}\label{app-wormhole}
\input{proofs/thm-wormhole}

\section{Proof of Proposition~\ref{thm-border}}\label{app-border}
\input{proofs/thm-border}

\section{Proof of Corollary~\ref{cor-border-1}}\label{app-border-1}
\input{proofs/cor-border-1}

\section{Proof of Corollary~\ref{cor-border-2}}\label{app-border-2}
\input{proofs/cor-border-2}

\section{Proof of Corollary~\ref{cor-border-3}}\label{app-border-3}
\input{proofs/cor-border-3}

\balance
\bibliographystyle{agsm}
\bibliography{refs}

\end{document}

%% file: proofs/thm-unstable.tex
\begin{pf}
The theorem is established by verifying that as long as $\rmp>1$, \eqref{eq-general-poly} has at least one root lying in the RHP (for any parameter configuration). The proof proceeds in three steps.

First, recall the known result that as long as $\rmp=1$, with the exception of $\{0,\pm\rmj2\}$, the remaining $2n-3$ roots of~\eqref{eq-general-poly} are confined within the LHP. While this result was identified in~\cite{yao2027emergence} to establish the stability of regular formations, we provide the intermediate derivations omitted therein. 
\\
Specifically, Lemma~\ref{thm-no-other-roots} ensures that~\eqref{eq-general-poly} admits no roots on the imaginary axis other than $\{0,\pm\rmj2\}$. By Propositions~\ref{thm-pmj2} and~\ref{thm-multi-zero}, $\{0,\pm\rmj2\}$ are simple roots when $\rmp=1$. Furthermore, evaluated at the particular parameter configuration where all $\alpha_i=\frac{\pi}{n}$ (and thus $\rmp=1$), Lemma~\ref{thm-negeigen} ensures that the remaining $2n-3$ roots lie in the LHP. Therefore, due to the continuous dependence of roots of a polynomial on its coefficients, the remaining $2n-3$ roots must be confined within the LHP as long as $\rmp=1$.

Second, Proposition~\ref{thm-pmj2} unveils a mechanism of sequential imaginary-axis crossings. It reveals that $\lambda=\pm\rmj2$ are simple roots whenever $\rmp$ takes an integer value. As $\rmp$ increases across these integer values, this pair of complex conjugate roots enters the RHP. Conversely, whenever $\rmp$ attains the next integer, a new pair originating from the LHP arrives at $\pm\rmj2$. Cumulatively, as $\rmp$ increases from one, exactly $\lceil\rmp-1\rceil$ pairs of complex conjugate roots sequentially enter the RHP, where $\lceil\cdot\rceil$ represents the ceiling function.
\\
Here, one might prematurely assume that instability is a foregone conclusion. However, it remains possible that these roots cross back into the LHP as the underlying parameters evolve, particularly before $\rmp$ attains the next integer. Resolving this uncertainty is critical, given that our ultimate objective is to ascertain the root distribution of~\eqref{eq-general-poly} exclusively for any integer $\rmp\geq2$. 

Third, we will establish two critical claims. (i) Whenever $\rmp$ is fixed, the roots entering the RHP via $\pm\rmj2$ never cross back into to the LHP. (ii) For any $\rmp>1$, even in the worst-case scenario where some of these roots coalesce at the origin, at least one root remains trapped in the RHP. Together, these claims mathematically ensures that as long as $\rmp>1$, \eqref{eq-general-poly} has at least one root lying in the RHP.

For the roots entering the RHP via $\pm\rmj2$ to return to the LHP, they must cross the imaginary axis in the opposite direction. Because~\eqref{eq-general-poly} admits no purely imaginary roots other than $\{0,\pm\rmj2\}$, the origin is the only possible gateway for such reverse crossings whenever $\rmp$ is fixed. It is precisely when these roots reach the origin that $\lambda=0$ becomes a multiple root. 
As governed by Proposition~\ref{thm-multi-zero}, for any $\rmp>1$, there are two exceptional scenarios under which this multiplicity occurs. 
\\
In the first scenario where $m\geq2$ entries of $\{\rmz_i\}_{i=1}^n$ are zero, $\lambda=0$ becomes an $m$-fold root. Then, as established in Proposition~\ref{thm-border}, when these zero entries are subject to sufficiently small perturbations, the bifurcating roots lie in the RHP. Therefore, whether the underlying parameters approach zero (causing roots to coalesce) or deviate from zero (causing roots to bifurcate), the roots entering the RHP via $\pm\rmj2$ cannot cross back into the LHP. Nevertheless, at most $m-1$ of these roots can coalesce at the origin. Thereafter, it is critical to determine whether any roots still remain trapped in the RHP. 
\\
Given that a total of $\lceil\rmp-1\rceil$ pairs of complex conjugate roots have sequentially entered the RHP, and subject to the capacity constraint $m\leq\left\lfloor\frac{4}{3}\rmp\right\rfloor$, where $\lfloor\cdot\rfloor$ represents the floor function, the minimum number of roots that remain trapped in the RHP, denoted by $N_{\Rhp}$, satisfies: 
\begin{align*}
    N_{\Rhp} = 2\lceil\rmp-1\rceil - (m-1) 
    \geq 2\lceil\rmp-1\rceil - \left\lfloor\frac{4}{3}\rmp\right\rfloor + 1.
\end{align*}
For $1<\rmp\leq2$, since $\lceil\rmp-1\rceil=1$ and $\left\lfloor\frac{4}{3}\rmp\right\rfloor\leq2$, it holds that  $N_{\Rhp}\geq2\times1-2+1=1$. For $\rmp>2$, it holds that $N_{\Rhp}\geq2\left(\rmp-1\right)- \frac{4}{3}\rmp + 1=\frac{2}{3}\rmp-1>0$. Since $N_{\Rhp}$ is an integer, $N_{\Rhp}>0$ guarantees $N_{\Rhp}\geq1$. Therefore, $N_{\Rhp}\geq1$ for any $\rmp>1$.
\\
In the second scenario where all $\rmz_i\neq0$ and $\sum_{i=1}^n{\frac{\rmz_i+1}{\rmz_i^2}}=0$, $\lambda=0$ becomes a double root. As governed by Proposition~\ref{thm-wormhole}, under a sufficiently small perturbation such that $\sum_{i=1}^n{\frac{\rmz_i+1}{\rmz_i^2}}=\epsilon$, a real root $\lambda(\epsilon)$ bifurcates from the origin; refer to~\eqref{eq-wormhole} for its expression. We will prove that $\lambda(\epsilon)$ indeed originates from an inherent real root among the remaining $2n-3$ roots, rather than from any of the roots entering the RHP via $\pm\rmj2$. Once this is established, claims (i) and (ii) hold. 

For notational brevity, we temporarily omit the explicit dependence on $\alpha$, denoting~\eqref{eq-general-poly} simply as $\chi(\lambda)$. Given that $\lambda=0$ is always a root of $\chi(\lambda)$, we can factorize it as
$\chi(\lambda)=\lambda\ttQ(\lambda)$. 
In a neighborhood of $\lambda=0$, it holds that
\begin{align*}
    \ttQ(\lambda)=\chi^\prime(0)+\rmO(\lambda),
\end{align*} 
where $\chi^\prime(0) = \epsilon\prod_{j=1}^n {2\rmz_j^2}$ is an intermediate result from Proposition~\ref{thm-wormhole}; refer to~\eqref{eq-chi'(0)}. Thus, we have
\begin{align*}
    \sign{(\ttQ(0))} = \sign{(\epsilon)} = -\sign{(\lambda(\epsilon))},
\end{align*}
where the second equality follows from~\eqref{eq-wormhole}. Furthermore, express $\ttQ(\lambda)$ as 
\begin{align*}
    \ttQ(\lambda) = \Tilde{\ttQ}(\lambda)\prod_{j=1}^k{\left(\lambda-\lambda_j\right)^{\mu_j}},
\end{align*}
where each $\lambda_j>0$ is a distinct positive real root of $\ttQ(\lambda)$ with multiplicity $\mu_j$, and $\Tilde{\ttQ}(\lambda)$  has no roots on the positive real axis. As such, $\ttQ(\lambda)$ has exactly
$\mu\coloneqq\sum_{j=1}^k{\mu_k}$ positive real roots, counting multiplicities.
\\
Next, assume $\epsilon<0$, then $\ttQ(0)<0$ and  $\lambda(\epsilon)>0$. Because $\lim_{\lambda\to+\infty}\ttQ(\lambda)=+\infty$ and $\lim_{\lambda\to+\infty}\left(\lambda-\lambda_j\right)=+\infty$, it dictates that $\lim_{\lambda\to+\infty}\Tilde{\ttQ}(\lambda)=+\infty>0$. Because $\Tilde{\ttQ}(\lambda)$ is continuous and has no roots on the positive real axis, it must remain positive over the positive real axis. Moreover, since $\ttQ(0)<0$ ensures that $\lambda=0$ is not a root of $\ttQ(\lambda)$, it dictates that $\Tilde{\ttQ}(0)\neq0$. Therefore, by continuity, we obtain $\Tilde{\ttQ}(0)>0$. Furthermore, evaluating $\ttQ(\lambda)$ at $\lambda=0$ yields
$\ttQ(0) = \left(-1\right)^\mu\Tilde{\ttQ}(0)\prod_{j=1}^k{\lambda_j^{\mu_j}}$. 
Since $\ttQ(0)<0$, it dictates that $\mu$ is odd. Therefore, the total number of positive real roots of $\ttQ(\lambda)$, counting multiplicities, is an odd integer.
\\
Then, recall that a total of $\lceil\rmp-1\rceil$ pairs of complex conjugate roots have sequentially entered the RHP. Whether the underlying parameters approach or deviate from the condition of the first scenario, these roots cannot cross back into the LHP. Beside, since $\ttQ(0)\neq0$, none of them coalesces at the origin. Therefore, even if some of these roots resolve into positive real roots as the underlying parameters evolve, they invariably yield an even number of positive real roots. Since the total number of positive real roots of $\ttQ(\lambda)$ is an odd integer, $\lambda(\epsilon)$ does not originate from any of these roots.
\\
Furthermore, consider the extreme case where $\rmp=n-1$ so that a total of $\lceil\rmp-1\rceil=n-2$ pairs of complex conjugate roots enter the RHP. Among the remaining $2n-3$ roots, this exhaustion leaves exactly one root, which is inherently guaranteed to be a real root. Therefore, $\lambda(\epsilon)$ originates precisely from this inherent real root. On the other hand, when $\epsilon>0$, we have $\lambda(\epsilon)<0$, which means that this inherent real root retreats to the negative real axis. This completes the proof.

The remaining discussion is appended for the interested reader. Indeed, the inherent real root is confined to the negative real axis when $\rmp=1$ (since $\sum_{i=1}^n{\frac{\rmz_i+1}{\rmz_i^2}}>0$ when $\rmp=1$). However, it can migrate toward the positive real axis for any integer $\rmp\geq2$ (since $\sum_{i=1}^n{\frac{\rmz_i+1}{\rmz_i^2}}<0$ becomes attainable for any integer $\rmp\geq2$). More precisely, it could be established that there exists a critical threshold $1<\rmp_\rmc<2$ such that for any $\rmp\geq\rmp_\rmc$, the underlying parameters can transit across the hypersurface defined by $\sum_{i=1}^n{\frac{\rmz_i+1}{\rmz_i^2}}=0$ with all $\rmz_i\neq0$, thereby allowing this root to transit between the two halves of the real axis. In the extreme case where $\rmp=n-1$, once this root transits onto the positive real axis, the LHP is left completely without roots.  
\end{pf}

%% file: figures/full.tex
\begin{figure*}
    \begin{minipage}{\columnwidth}
        \centering
        \includegraphics[height=0.5\textwidth]{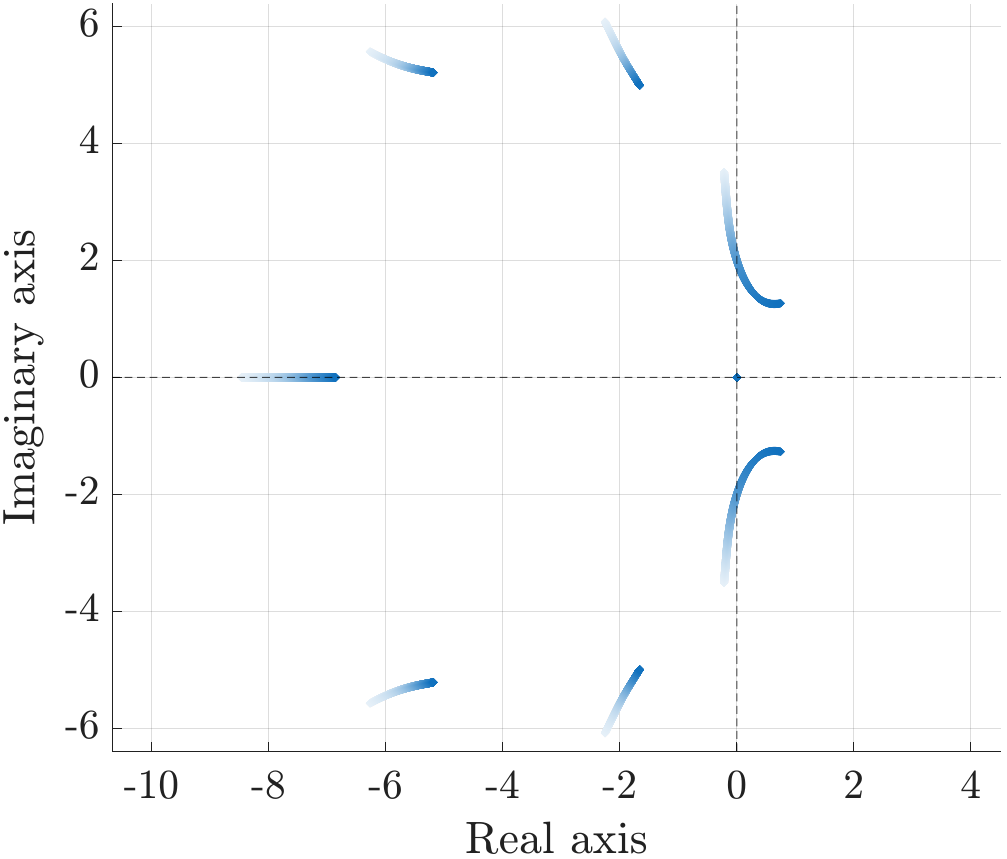}
        \captionof{figure}{Illustration of
        $\Real{\left.\dv{\lambda}{\rmp}\right|_{\lambda=\pm\rmj2}}>0$.}
        \label{fig-funnel}
    \end{minipage}
    \hspace{\columnsep}
    \begin{minipage}{\columnwidth}
        \centering
        \includegraphics[height=0.5\textwidth]{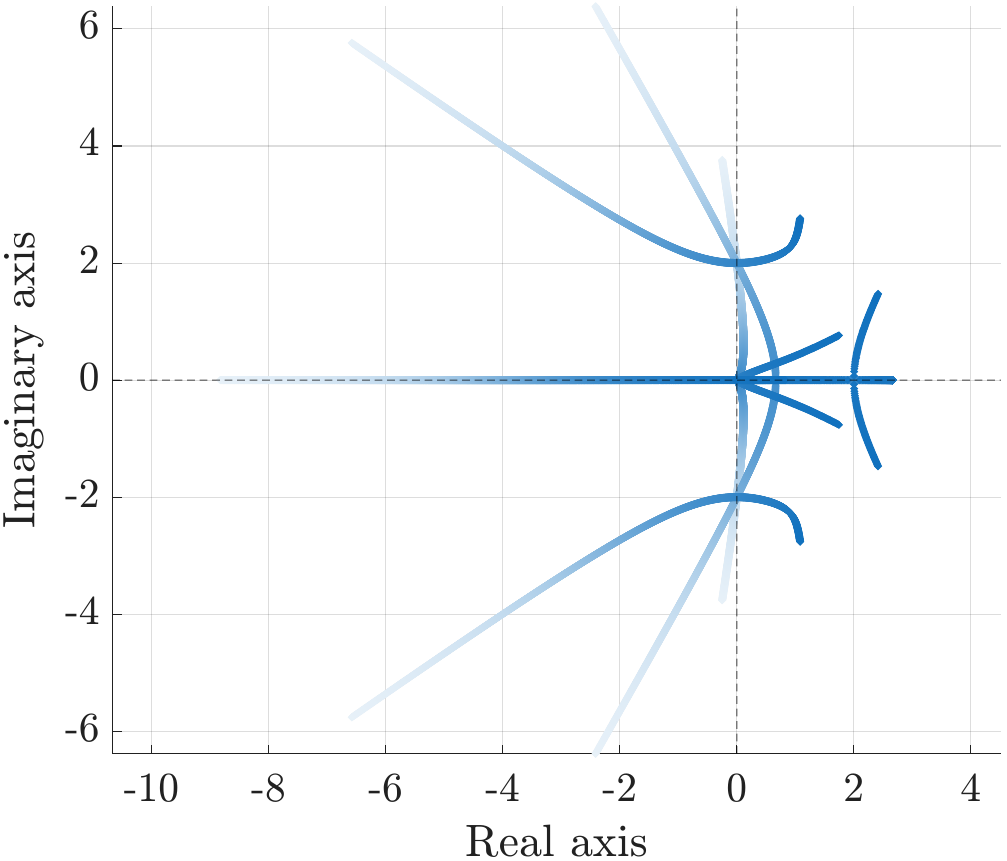}
        \captionof{figure}{The root locus of~\eqref{eq-general-poly} with respect to $\rmp$.}
        \label{fig-locus}
    \end{minipage}

    \vspace{1em}

    \begin{minipage}{\textwidth}
        \centering
        \includegraphics[height=0.25\textwidth]{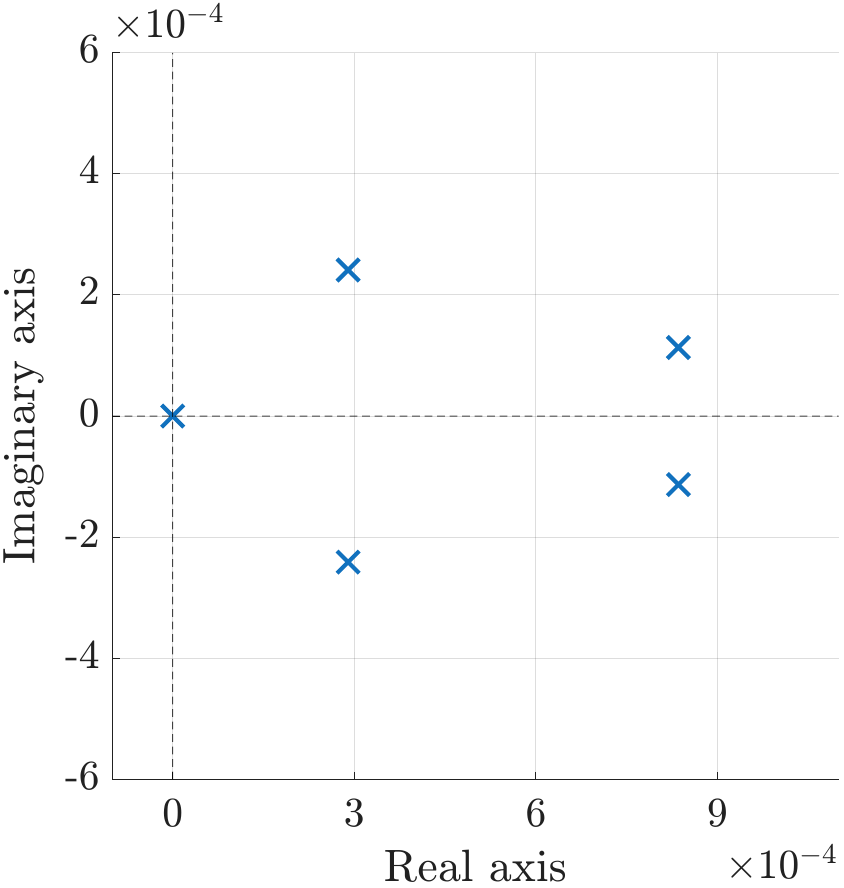}
        \includegraphics[height=0.25\textwidth]{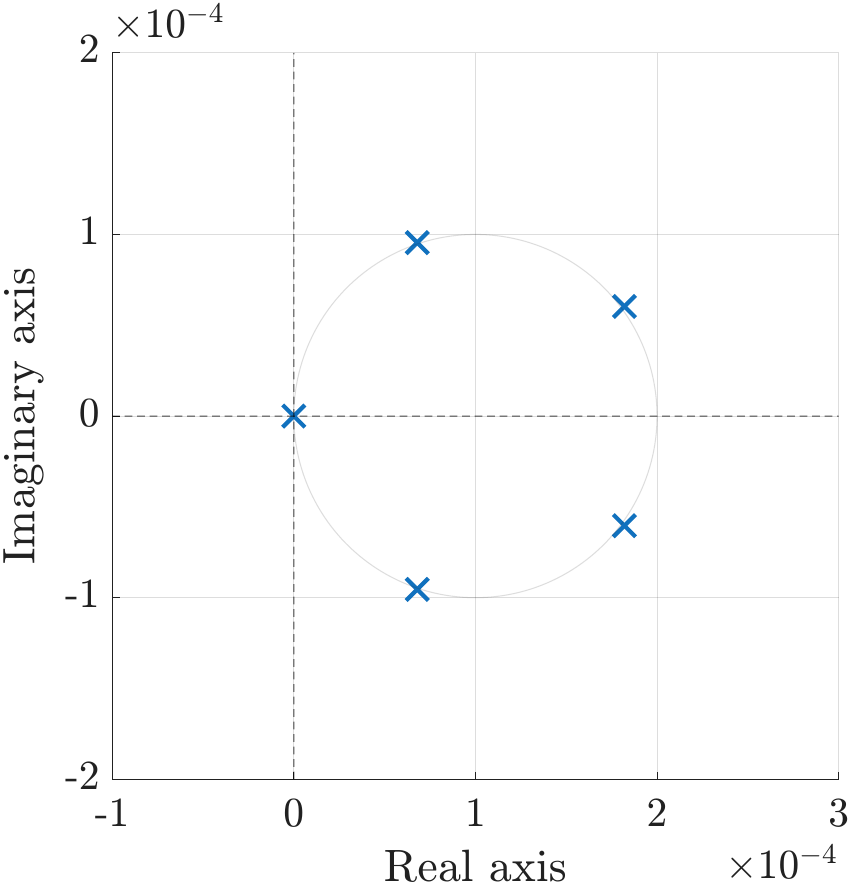}
        \includegraphics[height=0.25\textwidth]{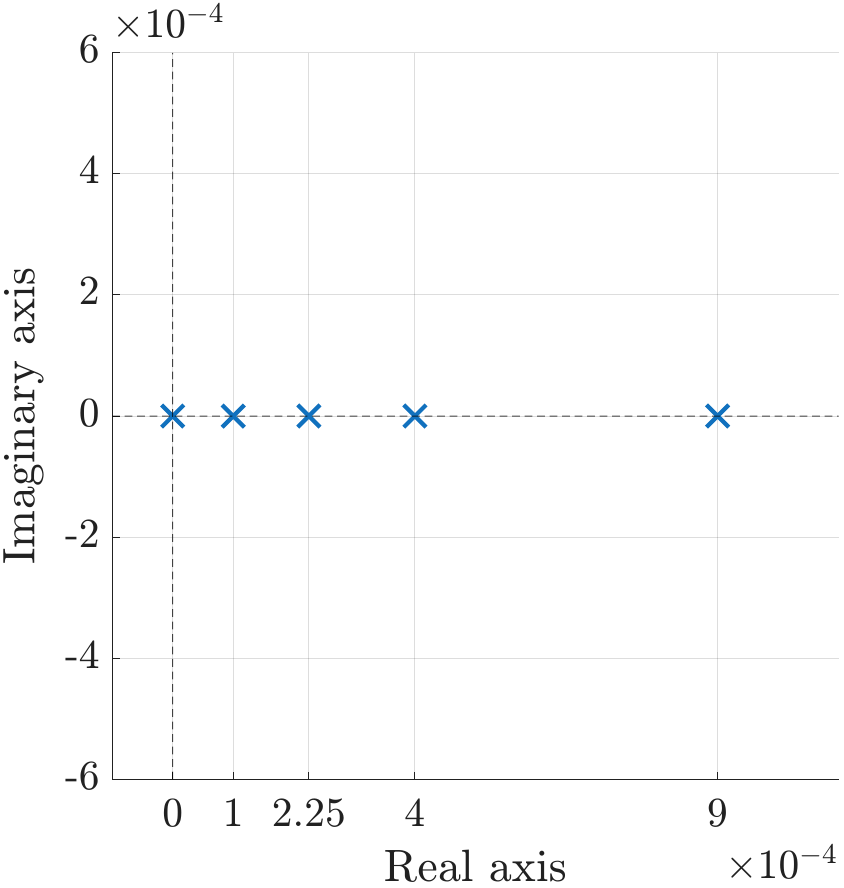}
        \includegraphics[height=0.25\textwidth]{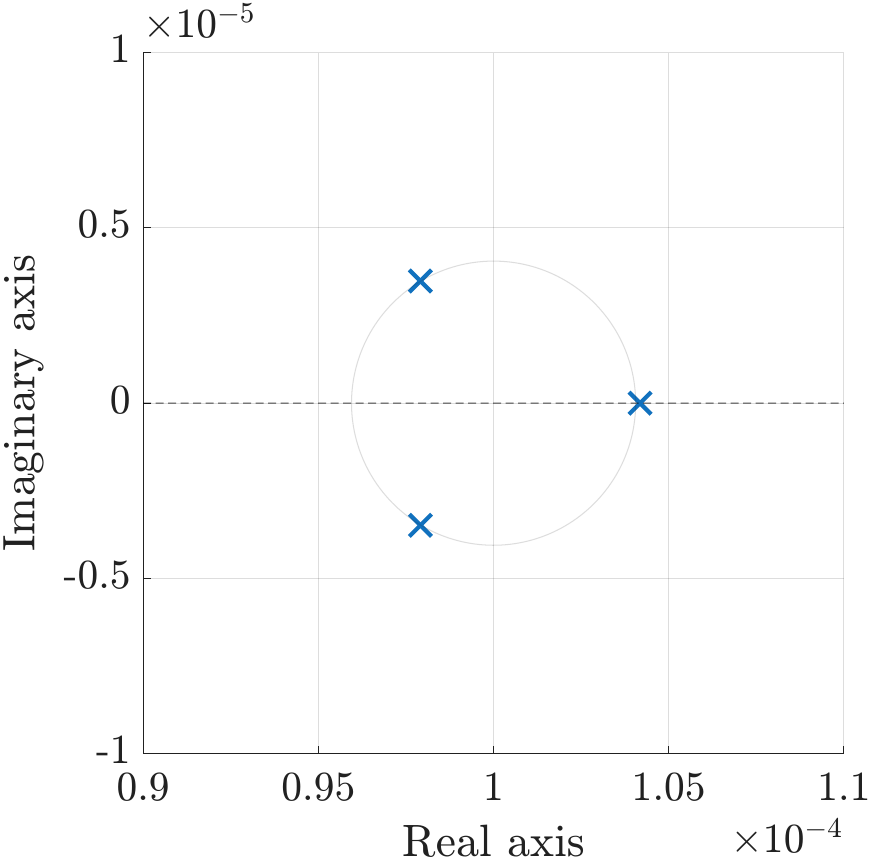}
        \captionof{figure}{Bifurcation of
        $\lambda=0$ due to sufficiently small perturbations.}
        \label{fig-border}
    \end{minipage}

    \vspace{1em}
    \hrule
\end{figure*}

%% file: proofs/thm-negeigen.tex
While the idea behind this proof is simple, the detailed derivation is tedious; therefore, we provide only a proof sketch outlining the main steps and core logic. 
\\
When all $\alpha_i=\frac{\pi}{n}$, the roots of~\eqref{eq-general-poly} are explicitly given by
\begin{align}\label{eq-formu-polyroot}
\lambda = -\left(\rmz + \omega_i\right) \pm \sqrt{\left(\rmz +\omega_i\right)^2-2\rmz^2\left(1-\omega_i\right)},
\end{align}
where $\rmz=1+\cot{\left(\frac{\pi}{n}\right)}$, and $\omega_i\coloneqq e^{\rmj2\pi\left(i-1\right)/n}\in\mathbb{C}$ are the $n$-th roots of unity. Let $\phi_i\coloneqq{2\pi\left(i-1\right)}/{n}$, then $\omega_i=e^{\rmj\phi_i}$.
Furthermore, write
\begin{align}
    -\left(\rmz+e^{\rmj\phi_i}\right) &= \rma_{i,1} + \rmj\rmb_{i,1}, \label{eq-a_i1} \\
    \sqrt{\left(\rmz+e^{\rmj\phi_i}\right)^2-2\rmz^2\left(1-e^{\rmj\phi_i}\right)} &= \rma_{i,2}+\rmj\rmb_{i,2}. \label{eq-a_i2}
\end{align}
Since $\rmz>1$ and $-1\leq\Real{\left(e^{\rmj\phi_i}\right)}\leq1$, we have $\rma_{i,1}<0$. With a slight abuse of notation, let $\rmz=\rma+\rmj\rmb$. It holds that $\Real{\sqrt{\rmz}}>0$ if $\rma>0$. Therefore, we can conclude that $\rma_{i,2}>0$ since
$\Real{\left( \left(\rmz+e^{\rmj\phi_i}\right)^2-2\rmz^2\left(1-e^{\rmj\phi_i}\right) \right)}>0$. 
\\
We summarize the following four cases.
\\
\noindent\textbf{Case 1:} For $i=1$, we can easily deduce that $\lambda=0$ and $\lambda=-2\left(\rmz+1\right)<0$ are the solutions of~\eqref{eq-formu-polyroot}.
\\
\noindent\textbf{Case 2:} For $i=2$, the idea is to prove that $\lambda = \rmj2$ is one of the solutions of~\eqref{eq-formu-polyroot}. In this scenario, $\rma_{2,1}+\rma_{2,2}=0$ and $\rmb_{2,1}+\rmb_{2,2}=2$. Consequently, the other solution has a negative real part equal to $\rma_{2,1}-\rma_{2,2}=2\rma_{2,1}<0$. To this end, it suffices to prove $\rma_{2,2}^2-\rmb_{2,2}^2 = \rma_{2,1}^2 - \left(2-\rmb_{2,1}\right)^2$ and $2\rma_{2,2}\rmb_{2,2} = 2\rma_{2,1}\left(\rmb_{2,1}-2\right)$.
\\
\noindent\textbf{Case 3:} For $i\in\{3,4,\ldots,n-1\}$, we aim to prove that $\rma_{i,1}\pm \rma_{i,2}<0$. Since $\rma_{i,1}<0$ and $\rma_{i,2}>0$, it is equivalent to proving $\rma_{i,1}^2-\rma_{i,2}^2>0$. From~\eqref{eq-a_i1} we derive $\rma_{i,1}^2=\left(\rmz+\cos{\phi_i}\right)^2$. Next, let
\begin{align}\label{eq-Phi-1}
    \Phi_i &\coloneqq \left(\rmz+e^{\rmj\phi_i}\right)^2-2\rmz^2\left(1-e^{\rmj\phi_i}\right). 
\end{align}
Combining~\eqref{eq-a_i2} and \eqref{eq-Phi-1} yields
\begin{subequations}\label{eq-Phi-2}\begin{align}
    2\rma_{i,2}^2 &=  \Real{\Phi_i} + \sqrt{ \left( \Real{\Phi_i} \right)^2 + \left( \Img{\Phi_i} \right)^2 }, \quad\text{where} \nonumber \\
    \Real{\Phi_i} &= -\rmz^2 + 2\cos{\phi_i}\left(\rmz^2+\rmz\right) + \cos{2\phi_i}, \\
    \Img{\Phi_i} &= 2\sin{\phi_i}\left(\rmz^2+\rmz\right) + \sin{2\phi_i}.
\end{align}\end{subequations}
Substituting $\rma_{i,1}^2=\left(\rmz+\cos{\phi_i}\right)^2$ and~\eqref{eq-Phi-2} into $\rma_{i,1}^2-\rma_{i,2}^2>0$ yields
\begin{equation*}\begin{aligned}
    \:& 2\left(\rmz+\cos{\phi_i}\right)^2 - \Real{\Phi_i} - \sqrt{ \left( \Real{\Phi_i} \right)^2 + \left( \Img{\Phi_i} \right)^2 } \\
    = \:& \rmz^2\left(2-2\cos{\phi_i}\right) + \rmz_i^2 + 2\rmz_i\cos{\phi_i} + 1 \\
    \:& - \sqrt{ \left( \Real{\Phi_i} \right)^2 + \left( \Img{\Phi_i} \right)^2 } \\
    = \:& \rmz^2\left(2-2\cos{\phi_i}\right) + \left(\rmz+\cos{\phi_i}\right)^2 + \sin^2{\phi_i} \\
    \:& - \sqrt{ \left( \Real{\Phi_i} \right)^2 + \left( \Img{\Phi_i} \right)^2 } > 0.
\end{aligned}\end{equation*}
Since $\cos{\phi_i}<1$ for all $i\geq2$, we have
\begin{align*}
    \:& \rmz^2\left(2-2\cos{\phi_i}\right) + \left(\rmz+\cos{\phi_i}\right)^2 + \sin^2{\phi_i}>0 \\
    \:& \Rightarrow 2\left(\rmz+\cos{\phi_i}\right)^2 - \Real{\Phi_i}>0.
\end{align*}
Therefore, $\rma_{i,1}^2-\rma_{i,2}^2>0$ is equivalent to the condition $\Delta_{i}>0$, where
\begin{align*}
    \Delta_{i} \coloneqq \left( 2\left(\rmz+\cos{\phi_i}\right)^2 - \Real{\Phi_i} \right)^2 
    - \left( \Real{\Phi_i} \right)^2 - \left( \Img{\Phi_i} \right)^2.
\end{align*}
Substituting~\eqref{eq-Phi-2} into $\Delta_{i}$ gives rise to a quadratic function (in the form of $f(\cos{\phi_i})=\rma\cos^2{\phi_i}+\rmb\cos{\phi_i}+\rmc$). $\Delta_{i}>0$ can then be proved by evaluating the vertex and discriminant of that quadratic function. 
\\
\noindent\textbf{Case 4:} For $i=n$, the analysis is similar to that of $i=2$. Since $\lambda=-\rmj2$ is one of the solutions of~\eqref{eq-formu-polyroot}, the other solution has a negative real part equal to $2\rma_{n,1}<0$.
\\
Consolidating all cases, with the exception of $\{0,\pm\rmj2\}$, all remaining solutions of~\eqref{eq-formu-polyroot} have negative real parts. This completes the proof.
\qed

%% file: proofs/thm-no-other-roots.tex
For the sake of contradiction, suppose that there exists $\omega\notin\{0,\pm2\}$ such that $\lambda = \rmj\omega$ is a root. This necessitates that $\prod_{i=1}^n{\Omega_i} = 1$, where
\begin{align*}
    \Omega_i \coloneqq \frac{2\rmz_i^2-\omega^2+\rmj2\rmz_i\omega}{2\rmz_i^2-\rmj2\omega}.
\end{align*}
Taking the complex modulus on both sides immediately yields a necessary condition $\prod_{i=1}^n{\abs*{\Omega_i}} = 1$, where $\abs*{\cdot}$ denotes the complex modulo. A straightforward derivation of the squared complex modulus yields
\begin{align*}
    \abs*{\Omega_i}^2 = \frac{ \left(2\rmz_i^2-\omega^2\right)^2 + \left(2\rmz_i\omega\right)^2 }{ \left(2\rmz_i^2\right)^2+\left(2\omega\right)^2 } = \frac{4\rmz_i^4+\omega^4}{4\rmz_i^4+4\omega^2}.
\end{align*}
Clearly, 
$\abs*{\Omega_i}>1$ when $\abs{\omega}>2$ and, conversely, $\abs*{\Omega_i}<1$ when $0<\abs{\omega}<2$. Both scenarios contradict $\prod_{i=1}^n{\abs*{\Omega_i}} = 1$. 
This completes the proof.
\qed

%% file: proofs/thm-pmj2.tex
We prove the first and second statements in Parts 1 and 2, respectively.
\\
\noindent\textbf{Part 1:} For notational brevity, we temporarily omit the explicit dependence on $\alpha$, denoting~\eqref{eq-general-poly} simply as $\chi(\lambda)$. As long as $\lambda\neq\rmz_i^2$ for all $i\in\calV$, the characteristic equation $\chi(\lambda) = 0 $ is equivalent to
\begin{align*}
    \prod_{i=1}^n { \frac{\lambda^2+2\rmz_i\lambda+2\rmz_i^2}{2\rmz_i^2-2\lambda} } = 1.
\end{align*}
Let $\lambda=\rmj2$, it yields that
\begin{align*}
    \abs*{\lambda^2+2\rmz_i\lambda+2\rmz_i^2}^2 &= \left(2\rmz_i^2-4\right)^2 + \left(4\rmz_i\right)^2 = 4\rmz_i^4 + 16, \\
    \abs*{2\rmz_i^2-2\lambda}^2 &= \left(2\rmz_i^2\right)^2 + \left(-4\right)^2 = 4\rmz_i^4 + 16,
\end{align*}
where $\abs*{\cdot}$ denotes the complex modulus. Therefore, 
\begin{align*} 
    \abs*{ \left. \frac{\lambda^2+2\rmz_i\lambda+2\rmz_i^2}{2\rmz_i^2-2\lambda} \right|_{\lambda=\rmj2} } = 1.
\end{align*}
Thus, it holds for some $\phi_i\in[-\pi,\pi)$ that
\begin{align*}
    \;& \left. \frac{\lambda^2+2\rmz_i\lambda+2\rmz_i^2}{2\rmz_i^2-2\lambda} \right|_{\lambda=\rmj2} \\
    = \;& \frac{\rmz_i^2-2+j2\rmz_i}{\rmz_i^2-j2} 
    = \frac{\left(\lambda^2+2\rmz_i\lambda+2\rmz_i^2\right)\left(\rmz_i^2+j2\right)}{\left(\rmz_i^2\right)^2+2^2} \\
    = \;& \frac{\left(\rmz_i^4-2\rmz_i^2-4\rmz_i+\rmj\left(2\rmz_i^3+2\rmz_i^2-4\right)\right)}{\rmz_i^4+4} = e^{\rmj\phi_i} .
\end{align*}
Since
\begin{align*}
    \cot{\phi_i} &= \frac{\rmz_i^4-2\rmz_i^2-4\rmz_i}{2\rmz_i^3+2\rmz_i^2-4} 
    = \frac{\left(\rmz_i^2-2\rmz_i\right)\left(\rmz_i^2+2\rmz_i+2\right)}{\left(2\rmz_i-2\right)\left(\rmz_i^2+2\rmz_i+2\right)} \\
    &= \frac{\left(\rmz_i-1\right)^2-1}{2\left(\rmz_i-1\right)} 
    = \frac{\cot^2{\alpha_i}-1}{2\cot{\alpha_i}} = \cot{2\alpha_i},
\end{align*}
it immediately implies that
\begin{align}\label{eq-j2alpha}
    \left. \frac{\lambda^2+2\rmz_i\lambda+2\rmz_i^2}{2\rmz_i^2-2\lambda} \right|_{\lambda=\rmj2} = e^{\rmj2\alpha_i}.
\end{align}
Therefore,  
\begin{align*}
    \prod_{i=1}^n {\left. \frac{\lambda^2+2\rmz_i\lambda+2\rmz_i^2}{2\rmz_i^2-2\lambda} \right|_{\lambda=\rmj2}} = \prod_{i=1}^n {e^{\rmj2\alpha_i}} = e^{\rmj2\rmp\pi} = 1
\end{align*}
holds, and thus $\lambda=\rmj2$ is a root, if and only if $\rmp$ takes an integer value.
\\
Next, a straightforward derivation yields
\begin{eqnarray}\label{eq-chi-prime}\begin{aligned}
    \chi^\prime(\lambda) = &\; \sum_{i=1}^n {\frac{2\lambda+2\rmz_i}{\lambda^2+2\rmz_i\lambda+2\rmz_i^2}} \prod_{j=1}^n {\left(\lambda^2+2\rmz_j\lambda+2\rmz_j^2\right)} \\
    & + \sum_{i=1}^n {\frac{2}{2\rmz_i^2-2\lambda}} \prod_{j=1}^n {\left(2\rmz_j^2-2\lambda\right)}.
\end{aligned}\end{eqnarray}
The root $\lambda=\rmj2$ has a multiplicity greater than one if and only if $\chi^\prime(\rmj2) = 0$. The two product terms are necessarily equal and non-zero when $\lambda=\rmj2$. By factoring out these two terms, $\chi^\prime(\rmj2)=0$ if and only if the remaining sum is zero. A straightforward derivation yields
\begin{align*}
    \left. \frac{2\lambda+2\rmz_i}{\lambda^2+2\rmz_i\lambda+2\rmz_i^2} \right|_{\lambda=\rmj2} 
    &= \frac{\rmj2+\rmz_i}{\rmz_i^2-2+j2\rmz_i} \\
    &= \frac{\left(\rmj2+\rmz_i\right)\left(\rmz_i^2-2-j2\rmz_i\right)}{\left(\rmz_i^2-2\right)^2+\left(2\rmz_i\right)^2} \\
    &= \frac{\rmz_i^3+2\rmz_i-\rmj4}{\rmz_i^4+4}, \\
    \left. \frac{2}{2\rmz_i^2-2\lambda} \right|_{\lambda=\rmj2} 
    &= \frac{1}{\rmz_i^2-\rmj2} = \frac{\rmz_i^2+\rmj2}{\rmz_i^4+4}.
\end{align*}
Evaluating the imaginary part of their sum, we obtain
\begin{align}\label{eq-Im>0-j2}
     \Img{\left( 
     \left. \frac{2\lambda+2\rmz_i}{\lambda^2+2\rmz_i\lambda+2\rmz_i^2} \right|_{\lambda=\rmj2} 
     + \left. \frac{2}{2\rmz_i^2-2\lambda} \right|_{\lambda=\rmj2} 
     \right)}  = \frac{-2}{\rmz_i^4+4}.
\end{align}
Since this imaginary part is strictly negative, the remaining sum itself does not vanish. Hence, $\chi^\prime(\rmj2)\neq 0$, which guarantees that $\lambda=\rmj2$ is a simple root.
\\
Following an analogous procedure, we can derive the corresponding symmetric evaluations when $\lambda=-\rmj2$:
\begin{align}
    &\quad \left. \frac{\lambda^2+2\rmz_i\lambda+2\rmz_i^2}{2\rmz_i^2-2\lambda} \right|_{\lambda=-\rmj2} 
    = e^{-\rmj2\alpha_i}, \label{eq-j2alpha-minus} \\
    &\Img{\left( 
    \left. \frac{2\lambda+2\rmz_i}{\lambda^2+2\rmz_i\lambda+2\rmz_i^2} \right|_{\lambda=-\rmj2} 
    + \left. \frac{2}{2\rmz_i^2-2\lambda} \right|_{\lambda=-\rmj2} 
    \right)}  = \frac{2}{\rmz_i^4+4}. \label{eq-Im>0-j2-minus}
\end{align}
Then, it can be proved that $\lambda=-\rmj2$ is a root if and only if $\rmp$ takes an integer value, in which case $\chi^\prime(-\rmj2)\neq0$; therefore, $\lambda=-\rmj2$ is a simple root.
\\
\noindent\textbf{Part 2:} We now restore the explicit dependence of~\eqref{eq-general-poly} on $\alpha$. As long as $\lambda\neq\rmz_i^2$ for all $i\in\calV$, the characteristic equation $\chi(\lambda, \alpha)=0$ is equivalent to 
\begin{align*}
    \prod_{i=1}^n {\ttZ(\lambda,\alpha_i)} = e^{\rmj2m\pi}, \quad m\in\mathbb{N},
\end{align*}
where the rational function $\ttZ(\lambda,\alpha_i)$ is given by 
\begin{align*}
    \ttZ(\lambda,\alpha_i) \coloneqq \frac{\lambda^2+2\rmz_i\lambda+2\rmz_i^2}{2\rmz_i^2-2\lambda}.
\end{align*}
By taking the complex logarithm of both sides, we have 
\begin{align*}
    \sum_{i=1}^n {\ln{\ttZ(\lambda,\alpha_i)}} = \rmj2m\pi.
\end{align*}
For brevity, let $\ttZ_i \coloneqq \ttZ(\lambda,\alpha_i)$. Invoking the implicit function theorem and taking the total derivative of this logarithmic equation with respect to $\rmp$ via the chain rule, we obtain the following differential identity
\begin{align*}
    \sum_{i=1}^n {\left(
    \pdv{\ln{\ttZ_i}}{\lambda}\dv{\lambda}{\rmp} + \pdv{\ln{\ttZ_i}}{\alpha_i}\dv{\alpha_i}{\rmp} 
    \right)}
    = 0.
\end{align*}
We now evaluate this differential identity at $\lambda=\rmj2$. As established in~\eqref{eq-j2alpha}, we have $\ttZ(\rmj2,\alpha_i) = e^{\rmj2\alpha_i}$. Furthermore,
\begin{align}
    \sum_{i=1}^n { \left. \pdv{\ln{\ttZ_i}}{\alpha_i} \right|_{\lambda=\rmj2} \dv{\alpha_i}{\rmp}} 
    = \rmj2\sum_{i=1}^n {\dv{\alpha_i}{\rmp}} 
    = \rmj2\dv{}{\rmp} \sum_{i=1}^n{\alpha_i} 
    = \rmj2\pi.
\end{align}
Besides, a straightforward derivation yields that
\begin{align*}
    \pdv{\ln{\ttZ_i}}{\lambda} 
    = \frac{2\lambda+2\rmz_i}{\lambda^2+2\rmz_i\lambda+2\rmz_i^2} 
    + \frac{2}{2\rmz_i^2-2\lambda} .
\end{align*}
For brevity, write $\ttS(\rmj2)\coloneqq\sum_{i=1}^n{\left.\pdv{\ln{\ttZ_i}}{\lambda}\right|_{\lambda=\rmj2}}$. Taking into account~\eqref{eq-Im>0-j2}, we immediately yield that
\begin{align}
    \Img{(\ttS(\rmj2))} 
    = \sum_{i=1}^n {\Img{\left( \left. \pdv{\ln{\ttZ_i}}{\lambda} \right|_{\lambda=\rmj2} \right)}} 
    = \sum_{i=1}^n {\frac{-2}{\rmz_i^4+4}} < 0.
\end{align}
Therefore, $\ttS(\rmj2)\neq0$. It then follows from the differential identity that
\begin{equation}\begin{aligned}
    & \ttS(\rmj2)\left.\dv{\lambda}{\rmp}\right|_{\lambda=\rmj2}+\rmj2\pi = 0 \\
    & \Rightarrow \left.\dv{\lambda}{\rmp}\right|_{\lambda=\rmj2} 
    = \frac{-\rmj2\pi}{\ttS(\rmj2)} \\
    & \Rightarrow \Real{\left. \dv{\lambda}{\rmp} \right|_{\lambda=\rmj2}} 
    = \frac{-2\pi\Img{(\ttS(\rmj2))}}{\abs*{\ttS(\rmj2)}^2} > 0.
\end{aligned}\end{equation}
Let $\ttS(-\rmj2)\coloneqq\sum_{i=1}^n{\left.\pdv{\ln{\ttZ_i}}{\lambda}\right|_{\lambda=-\rmj2}}$. Following an analogous procedure using~\eqref{eq-j2alpha-minus} and \eqref{eq-Im>0-j2-minus}, we can derive the corresponding symmetric evaluations when $\lambda=-\rmj2$:
\begin{align}
    & \sum_{i=1}^n {\left.\pdv{\ln{\ttZ_i}}{\alpha_i}\right|_{\lambda=-\rmj2}\dv{\alpha_i}{\rmp}} 
    = -\rmj2\pi, \\
    & \Img{(\ttS(-\rmj2))} 
    = \sum_{i=1}^n{\frac{2}{\rmz_i^4+4}} > 0,
\end{align}
which eventually leads to an identical conclusion:
\begin{align}
    \Real{\left. \dv{\lambda}{\rmp} \right|_{\lambda=-\rmj2}} = \frac{2\pi\Img{(\ttS(-\rmj2)})}{\abs*{\ttS(-\rmj2)}^2} > 0.
\end{align}
This completes the proof.
\qed

%% file: proofs/thm-multi-zero-full.tex
For notational brevity, we temporarily omit the explicit dependence on $\alpha$, denoting~\eqref{eq-general-poly} simply as $\chi(\lambda)$. Let $m$ be the number of zero entries of $\{\rmz_i\}_{i=1}^n$.
\\
\noindent\textbf{Case 1: At least one entry is zero ($\boldsymbol{m\geq1}$).} \\
Without loss of generality, let $\rmz_i=0$ for $i\in\{1,2,\ldots,m\}$. Since 
\begin{align*}
    \chi(\lambda) = \:& \prod_{i=1}^n {\left(\lambda^2+2\rmz_i\lambda+2\rmz_i^2\right)} 
    - \prod_{i=1}^n {\left(2\rmz_i^2-2\lambda\right)} \\
    = \:&\lambda^{2m}\prod_{i=m+1}^n {\left(\lambda^2+2\rmz_i\lambda+2\rmz_i^2\right)} \\
    \:& - (-2)^m\lambda^m \prod_{i=m+1}^n {\left(2\rmz_i^2-2\lambda\right)},
\end{align*}
it is evident by inspection that $\mu(0)\geq m$. Reformulate $\chi(\lambda) = \lambda^m \ttQ(\lambda)$. If $\mu(0)> m$, then $\lambda=0$ must be a root of the quotient polynomial $\ttQ(\lambda)$, necessitating $\ttQ(0)=0$. But $\ttQ(0) = -(-2)^m \prod_{i=m+1}^n{2\rmz_i^2}\neq0$ since $\rmz_i\neq0$ for all $i\geq m+1$. Consequently, $\mu(0)$ is exactly equal to $m$. 
\\
\noindent\textbf{Case 2:  All entries are non-zero ($\boldsymbol{m = 0}$).} \\
The explicit formulation of $\chi^\prime(\lambda)$ has been established in~\eqref{eq-chi-prime}. Evaluating it at $\lambda=0$ straightforwardly yields
\begin{align}\label{eq-chi'(0)}
    \chi^\prime(0) = \sum_{i=1}^n {\frac{\rmz_i+1}{\rmz_i^2}} \prod_{j=1}^n {2\rmz_j^2}.
\end{align}
We have $\mu(0)\geq2$ if $\chi^\prime(0)=0$; otherwise, $\mu(0)=1$.
Since all $\rmz_i\neq0$, the common multiplier $\prod_{j=1}^n{2\rmz_j^2}$ is strictly non-zero. Then $\chi^\prime(0)=0$ is equivalent to the condition 
\begin{equation}\label{eq-surface}
    \sum_{i=1}^n {\frac{\rmz_i+1}{\rmz_i^2}} = 0\quad\text{with}\quad\text{all}~\rmz_i\neq0.
\end{equation}
Due to its exhaustive nature, we state the conclusion in advance: \eqref{eq-surface} is mathematically precluded for $\rmp=1$, yet attainable for any integer $\rmp\geq2$, in which case $\mu(0)$ is exactly equal to $2$. 
\\
Synthesizing Cases 1 and 2 yields Proposition~\ref{thm-multi-zero}. 
\\
The remainder is devoted to the proof of Case 2, which is divided into two parts and can be safely skipped unless the technical details are of particular interest. 
\\
\noindent\textbf{Part 1: Verification of $\boldsymbol{\mu(0)=2}$ under~\eqref{eq-surface}.} \\
In this step, we are going to demonstrate that $\chi^{\prime\prime}(0)\neq0$ when~\eqref{eq-surface} is given. 
To rigorously derive $\chi^{\prime\prime}(0)$ and simplify the notation, we first define two summation terms and their corresponding product polynomials as follows:
\begin{align*}
    \ttS_1(\lambda) &\coloneqq \sum_{i=1}^n {\frac{2\lambda+2\rmz_i}{\lambda^2+2\rmz_i\lambda+2\rmz_i^2}}, 
    &\ttS_2(\lambda) &\coloneqq \sum_{i=1}^n {\frac{2}{2\rmz_i^2-2\lambda}}, \\
    \ttP_1(\lambda) &\coloneqq \prod_{j=1}^n {\left( \lambda^2+2\rmz_j\lambda+2\rmz_j^2 \right)}, 
    &\ttP_2(\lambda) &\coloneqq \prod_{j=1}^n {\left( 2\rmz_j^2-2\lambda \right)}.
\end{align*}
Then, $\chi^{\prime}(\lambda)$ can be compactly rewritten as
\begin{align*}
    \chi^\prime(\lambda) = \ttS_1(\lambda) \ttP_1(\lambda) + \ttS_2(\lambda) \ttP_2(\lambda).
\end{align*}
The derivatives of the product polynomials exhibit an elegant adjoint relationship with their summation counterparts: 
\begin{align*}
    \ttP_1^\prime(\lambda) = \ttS_1(\lambda) \ttP_1(\lambda) \quad\text{and}\quad
    \ttP_2^\prime(\lambda) = -\ttS_2(\lambda) \ttP_2(\lambda).
\end{align*}
By differentiating $\chi^\prime(\lambda)$ and substituting the above relationship, it yields that
\begin{align*}
    \chi^{\prime\prime}(\lambda) 
    = \:& \left[ \ttS_1^\prime(\lambda) + \left(\ttS_1(\lambda)\right)^2 \right] \ttP_1(\lambda) \\
    & + \left[ \ttS_2^\prime(\lambda) - \left(\ttS_2(\lambda)\right)^2 \right] \ttP_2(\lambda).
\end{align*}
It follows that $\ttP_1(0) = \ttP_2(0) = \prod_{j=1}^n {2\rmz_j^2}$. We then evaluate the derivatives of the summation terms at $\lambda=0$. Evaluating each term in $\ttS_1(\lambda)$ at $\lambda=0$, we obtain
\begin{align*}
    \;& \left. \dv{}{\lambda} \left(\frac{2\lambda+2\rmz_i}{\lambda^2+2\rmz_i\lambda+2\rmz_i^2}\right) \right|_{\lambda=0} \\
    = \;& \left. 
    \frac{2\left(\lambda^2+2\rmz_i\lambda+2\rmz_i^2\right) - \left(2\lambda+2\rmz_i\right)^2}{\left(\lambda^2+2\rmz_i\lambda+2\rmz_i^2\right)^2} 
    \right|_{\lambda=0} \\
    = \;& \frac{ 2\left(2\rmz_i^2\right) - \left(2\rmz_i\right)^2 }{\left(2\rmz_i^2\right)^2} = 0.
\end{align*}
This cancellation dictates that $\ttS_1^\prime(0) = 0$. Similarly, for each term in $\ttS_2(\lambda)$ at $\lambda=0$, we obtain
\begin{align*}
    \left. \dv{}{\lambda}\left(\frac{2}{2\rmz_i^2-2\lambda}\right) \right|_{\lambda=0} 
    = \left. \frac{1}{\left(\rmz_i^2-\lambda\right)^2} \right|_{\lambda=0} 
    = \frac{1}{\rmz_i^4},
\end{align*}
which directly implies that $\ttS_2^\prime(0) = \sum_{i=1}^n{\frac{1}{\rmz_i^4}}$. Incorporating all these components and evaluating $\chi^{\prime\prime}(\lambda)$ at $\lambda=0$ yields the exact formulation:
\begin{align*}
    \chi^{\prime\prime}(0) = \left[ 
    \left( \sum_{i=1}^n {\frac{1}{\rmz_i}} \right)^2 
    + \sum_{i=1}^n {\frac{1}{\rmz_i^4}} 
    - \left (\sum_{i=1}^n {\frac{1}{\rmz_i^2}} \right)^2 
    \right] \prod_{j=1}^n {2\rmz_j^2}.
\end{align*}
Meanwhile, it follows from~\eqref{eq-surface} that 
\begin{align*}
    \sum_{i=1}^n {\frac{1}{\rmz_i}} = -\sum_{i=1}^n {\frac{1}{\rmz_i^2}}.
\end{align*}
Taking into account this relation, the squared summation terms in $\chi^{\prime\prime}(0)$ cancel out, which leads to
\begin{align}\label{eq-chi''(0)}
    \chi^{\prime\prime}(0) = \sum_{i=1}^n {\frac{1}{\rmz_i^4}} \prod_{j=1}^n {2\rmz_j^2} > 0.
\end{align}
We thus conclude that $\chi^{\prime\prime}(0)\neq0$ under~\eqref{eq-surface}; therefore, $\mu(0)$ is exactly equal to $2$ under~\eqref{eq-surface}. \\
\noindent\textbf{Part 2: Feasibility of~\eqref{eq-surface}.} \\
In this step, we investigate the feasibility of~\eqref{eq-surface}. 
We restrict our analysis to scenarios where $\rmp$ takes an integer value. \\ 
Since $\rmz_i \coloneqq \cot{\alpha_i}+1 \neq0$ and $\alpha_i\in(0,\pi)$, the domain is restricted to $\left(0,\frac{3}{4}\pi\right) \cup \left(\frac{3}{4}\pi,\pi\right)$. Let 
\begin{eqnarray}
    f(x) \coloneqq \frac{\cot{x}+2}{\left(\cot{x}+1\right)^2} ~\text{for}~ x \in \left(0,\frac{3}{4}\pi\right) \cup \left(\frac{3}{4}\pi,\pi\right).
\end{eqnarray}
We briefly introduce its property. First, we have $f(x)<0$ over $\left(x^\dagger,\pi\right)$, where $x^\dagger \coloneqq \acot{(-2)}$, and $f(x)>0$ otherwise. 
Second, we investigate the subadditivity of $f(x)$ by analyzing its second derivative:
\begin{align*}
    f^{\prime\prime}(x) = \frac{-4\left(\cot{x}-2\right)\left(\cot^2{x}+1\right)}{\left(\cot{x}+1\right)^4}.
\end{align*}
For any $x\in\left(0,\acot{2}\right)$, the inequality $\cot{x}>2$ strictly holds; therefore, $f^{\prime\prime}(x)<0$. Because $\lim_{x \to 0^+}{f(x)} = 0$, this strict concavity guarantees that $f(x)$ is subadditive over $\left(0,\acot{2}\right)$.
\\
The feasibility of~\eqref{eq-surface} is equivalent to the solvability of the following equation:
\begin{eqnarray}
    \ttF(\alpha) \coloneqq \sum_{i=1}^n{f(\alpha_i)} = 0 \quad\text{subject~to}\quad \sum_{i=1}^n {\alpha_i} = \rmp\pi.
\end{eqnarray}
When $\rmp=1$, at most one variable, say $\alpha_1$, can lie in the interval $\left(x^\dagger,\pi\right)$. Denote by $\epsilon\coloneqq\sum_{i=2}^n {\alpha_i}$ the sum of the remaining variables so that $\alpha_1 = \pi-\epsilon$. It inherently follows from $\alpha_1\in\left(x^\dagger,\pi\right)$ that $\epsilon\in\left(0,\acot{2}\right)$. Since these remaining variables are confined within $\left(0,\acot{2}\right)$, applying the subadditivity of $f(x)$ yields
\begin{align*}
    \sum_{i=2}^n{f(\alpha_i)}\geq f\left( \sum_{i=2}^n{\alpha_i} \right) = f(\epsilon).
\end{align*}
Therefore, we have
\begin{align*}
    \ttF(\alpha) &\geq f(\pi-\epsilon) + f(\epsilon) \\
    &= \frac{-\cot{\epsilon}+2}{\left(-\cot{\epsilon}+1\right)^2} 
    + \frac{\cot{\epsilon}+2}{\left(\cot{\epsilon}+1\right)^2} \\
    &= \frac{4}{\left(\cot^2{\epsilon}-1\right)^2}>0.
\end{align*}
Alternatively, if no variables lie in the interval $\left(x^\dagger,\pi\right)$, then it is trivial that $\ttF(\alpha)>0$ as all individual $f(\alpha_i)$ would be non-negative. Consequently, $\ttF(\alpha)>0$ strictly holds when $\rmp=1$. \\
However, $\ttF(\alpha)=0$ is solvable for any integer $\rmp\geq2$. To facilitate analysis, consider a specific connected domain where exactly $\rmp$ variables lie in $\left(\frac{3}{4}\pi,\pi\right)$ and the remaining variables lie in $\left(0,\frac{3}{4}\pi\right)$. \\
Construct a parameter configuration $\alpha^\dagger$ by setting $\alpha_i=\pi-\epsilon$ for $i\in\{1,2,\ldots,\rmp\}$, $\alpha_i=\epsilon^2$ for $i\in\{\rmp+1,\ldots,n-1\}$, and $\alpha_n$ as the exact compensator:
\begin{align*}
    \alpha_n = \rmp\pi - \sum_{i=1}^{n-1}{\alpha_i} = \rmp\epsilon - \left(n-\rmp-1\right)\epsilon^2,
\end{align*}
where $\epsilon>0$ is sufficiently small. This construction guarantees that $\alpha^\dagger$ remains within the considered domain. \\
Prior to evaluating the total sum $\ttF(\alpha)$, we first compute $f(\epsilon)$ and $f(\pi-\epsilon)$, starting with the Laurent series expansion for cotangent function:
\begin{align*}
    \cot{\epsilon} = \frac{1}{\epsilon} -\frac{\epsilon}{3} + \rmO{\left(\epsilon^3\right)}.
\end{align*}
To facilitate algebraic manipulation, let $y\coloneqq\cot{\epsilon}$ and rewrite $f(\epsilon)$ as a rational function of $y$:
\begin{align*}
    f(\epsilon) = \frac{y+2}{\left(y+1\right)^2} = \frac{1}{y+1} + \frac{1}{\left(y+1\right)^2}.
\end{align*}
Since $y=\cot{\epsilon}$ is arbitrarily large, we expand the two terms as series with respect to $y^{-1}$:
\begin{align*}
    \frac{1}{y+1} &= \frac{1}{y\left(1+y^{-1}\right)} 
    = y^{-1}\left( 1 - y^{-1} + y^{-2} + \rmO{\left(y^{-3}\right)} \right), \\
    \frac{1}{\left(y+1\right)^2} &= \frac{1}{y^2\left(1+y^{-1}\right)^2} 
    = y^{-2}\left( 1 - 2y^{-1} + \rmO{\left(y^{-2}\right)} \right).
\end{align*}
Summing these two expansions, we obtain an exact cancellation of the quadratic terms:
\begin{align}\label{eq-f(epsilon)}
    f(\epsilon) 
    = y^{-1} - y^{-3} + \rmO{\left(y^{-4}\right)}.
\end{align}
Rewriting $y^{-1}$ and $y^{-3}$ in terms of $\epsilon$ yields
\begin{align}
    y^{-1} &= \frac{1}{ \epsilon^{-1} - \epsilon/3 + \rmO{\left(\epsilon^3\right)} } 
    = \epsilon + \frac{1}{3}\epsilon^3 + \rmO{\left(\epsilon^5\right)}, \label{eq-y^{-1}} \\
    y^{-3} &= \frac{1}{ \left( \epsilon^{-1} - \epsilon/3 + \rmO{\left(\epsilon^3\right)} \right)^3 } 
    = \epsilon^3 + \rmO{\left(\epsilon^5\right)}. \label{eq-y^{-3}}
\end{align}
Substituting~\eqref{eq-y^{-1}} and \eqref{eq-y^{-3}} back into~\eqref{eq-f(epsilon)} yields
\begin{align}\label{eq-f(epsilon)-2}
    f(\epsilon) = \epsilon - \frac{2}{3}\epsilon^3 + \rmO{\left(\epsilon^4\right)}
    \approx \epsilon - \frac{2}{3}\epsilon^3,
\end{align}
where the higher-order terms $\rmO{\left(y^{-4}\right)}$ in~\eqref{eq-f(epsilon)} inherently bounds the overall precision to $\rmO{\left(\epsilon^4\right)}$.
\\
Similarly, we rewrite $f(\pi-\epsilon)$ as a rational function of $y$ via the identity $\cot{(\pi-\epsilon)} = -\cot{\epsilon}$:
\begin{align*}
    f(\pi-\epsilon) = \frac{-y+2}{\left(-y+1\right)^2} = -\frac{1}{y-1} + \frac{1}{\left(y-1\right)^2}.
\end{align*}
Then, we expand the two terms as series in $y^{-1}$:
\begin{align*}
    -\frac{1}{y-1} &=  -y^{-1}\left( 1 + y^{-1} + y^{-2} + \rmO{\left(y^{-3}\right)} \right), \\
    \frac{1}{\left(y-1\right)^2} &=  y^{-2}\left( 1 + 2y^{-1} + \rmO{\left(y^{-2}\right)} \right).
\end{align*}
Summing these two expansions, we again obtain an exact cancellation of the quadratic terms:
\begin{align}\label{eq-f(pi-epsilon)}
    f(\pi-\epsilon) 
    = -y^{-1} + y^{-3} + \rmO{\left(y^{-4}\right)}.
\end{align}
Substituting~\eqref{eq-y^{-1}} and \eqref{eq-y^{-3}} back into~\eqref{eq-f(pi-epsilon)} yields
\begin{align}\label{eq-f(pi-epsilon)-2}
    f(\pi-\epsilon)=  -\epsilon + \frac{2}{3}\epsilon^3 + \rmO{\left(\epsilon^4\right)} 
    \approx -\epsilon + \frac{2}{3}\epsilon^3.
\end{align}
\\
We are now ready to evaluate the total sum $\ttF(\alpha^\dagger)$. Taking into account~\eqref{eq-f(epsilon)-2} and~\eqref{eq-f(pi-epsilon)-2}, we have
\begin{align*}
    \ttF(\alpha^\dagger) 
    &= \rmp f(\pi-\epsilon) + \left( n-\rmp-1 \right)f(\epsilon^2) + f(\alpha_n) \\
    &\approx \rmp\left( -\epsilon+\frac{2}{3}\epsilon^3 \right) + \left(n-\rmp-1\right)\epsilon^2 + \left( \alpha_n-\frac{2}{3}\alpha_n^3 \right).
\end{align*}
Substituting $\alpha_n$, we obtain an exact cancellation of the linear and quadratic terms:
\begin{align*}
    -\rmp\epsilon + \left(n-\rmp-1\right)\epsilon^2 + \left( \rmp\epsilon - \left(n-\rmp-1\right)\epsilon^2 \right) = 0. 
\end{align*}
Finally, noting that $\alpha_n^3 \approx \left(\rmp\epsilon\right)^3$, we obtain
\begin{align*}
    \ttF(\alpha^\dagger) \approx \frac{2}{3}\rmp\epsilon^3 - \frac{2}{3}\left(\rmp\epsilon\right)^3 = \frac{2}{3}\rmp\left(1-\rmp^2\right)\epsilon^3 <0.
\end{align*}
Remaining within the considered connected domain, we construct a continuous path by shifting one of the $\rmp$ variables, say $\alpha_1$, toward $\frac{3}{4}\pi$ from the right. Given that $\alpha_1$ is initially near $\pi$, this deviation of approximately $\frac{\pi}{4}$ can be simultaneously added to $\alpha_n$ to maintain $\sum_{i=1}^n{\alpha_i}=\rmp\pi$. Consequently, because $\lim_{x \to \left(\frac{3}{4}\pi\right)^+}{f(x)} = +\infty$, this continuous variation smoothly drives the total sum $\ttF(\alpha)$ to $+\infty$. Because $\ttF(\alpha)$ is a continuous mapping over this connected domain, the image of $\ttF$ completely spans the interval $\left[\ttF(\alpha^\dagger),+\infty\right)$. Finally, since $\ttF(\alpha^\dagger)< 0$, the intermediate value theorem ensures that there exists at least one $\alpha$ such that $\ttF(\alpha)=0$. This completes the proof.
\qed

%% file: proofs/thm-wormhole.tex
It is established that $\mu(0)=2$ when $\sum_{i=1}^n{\frac{\rmz_i+1}{\rmz_i^2}}=0$ with all $\rmz_i\neq0$. By introducing sufficiently small perturbations, there must be one non-zero root that unfold from the original double root $\lambda=0$. For notational brevity, we temporarily omit the explicit dependence on $\alpha$, denoting~\eqref{eq-general-poly} simply as $\chi(\lambda)$. Let $\sum_{i=1}^n{\frac{\rmz_i+1}{\rmz_i^2}} = \epsilon\neq0$ be sufficiently small. Since $\lambda=0$ is a persistent root of $\chi(\lambda)$, we can factorize it as $\chi(\lambda)=\lambda\ttQ(\lambda)$. 
Taking into account the explicit formulations of $\chi^\prime(0)$ and $\chi^{\prime\prime}(0)$ in~\eqref{eq-chi'(0)} and \eqref{eq-chi''(0)}, respectively, the Taylor series expansion of the quotient polynomial $\ttQ(\lambda)$ in a neighborhood of $\lambda=0$ reads
\begin{align*}
    \ttQ(\lambda) &= \chi^\prime(0) + \frac{\chi^{\prime\prime}(0)}{2}\lambda + \rmO(\lambda^2) \\
    &= \ttP\epsilon + \frac{\ttP}{2}\left(\sum_{i=1}^n {\frac{1}{\rmz_i^4}}\right)\lambda + \rmO(\lambda^2),
\end{align*}
where $\ttP\coloneqq\prod_{j=1}^n {2\rmz_j^2}$. Since all $\rmz_i\neq0$, $\lambda=0$ is a root of $\ttQ(\lambda)$ if and only if $\epsilon=0$, in which case it is a simple root since $\chi^{\prime\prime}(0)\neq0$.
\\
To investigate the trajectory of this simple root for sufficiently small $\epsilon\neq0$, consider $f(\lambda,\epsilon)\coloneqq\ttQ(\lambda)=0$.
Since $f(0,0)=0$ and $\pdv{f}{\lambda}(0,0)\neq0$,
the implicit function theorem guarantees the existence of a unique continuously differentiable function $\lambda(\epsilon)$ defined in a neighborhood of $\epsilon=0$ such that $\lambda(0)=0$ and $f(\lambda(\epsilon),\epsilon)=0$.
\\
Suppose $\lambda(\epsilon)=\rmO(\epsilon)$, neglecting the higher-order terms $\rmO(\lambda^2)$ yields the following leading-order approximation for $\lambda(\epsilon)=\rmO(\epsilon)$:
\begin{align*}
    & \ttP\epsilon + \frac{\ttP}{2}\left(\sum_{i=1}^n {\frac{1}{\rmz_i^4}}\right)\lambda(\epsilon) = 0 \\
    & \Rightarrow \lambda(\epsilon) = -\frac{2\epsilon}{\sum_{i=1}^n{\rmz_i^{-4}}} + \rmO(\epsilon^2) = \rmO(\epsilon).
\end{align*}
Finally, in consideration that $\ttQ(\lambda)$ is a polynomial with real coefficients, any complex roots must appear as conjugate pairs. Since $\lambda(\epsilon)$ evolves continuously from a simple root $\lambda(0)=0$, it is necessarily a real root. This completes the proof. 
\qed

%% file: proofs/thm-border.tex
Let $\rmz_i = \epsilon_i \sim \epsilon$ for $i\in\{1,2,\ldots,m\}$. Substituting them into the characteristic equation $\chi(\lambda,\alpha)=0$ yields
\begin{align}\label{eq-waystation-1}
    \prod_{i=1}^m {\left( \lambda^2 + 2\epsilon_i\lambda + 2\epsilon_i^2 \right)} 
    = \ttP(\lambda) \prod_{i=1}^m {\left( 2\epsilon_i^2 - 2\lambda \right)},
\end{align}
where the rational function $\ttP(\lambda)$ is given by
\begin{align}\label{eq-P(lambda)}
    \ttP(\lambda) \coloneqq \prod_{j=m+1}^n 
    {\frac{ 2\rmz_j^2 - 2\lambda }{ \lambda^2 + 2\rmz_j\lambda + 2\rmz_j^2 }}.
\end{align}
Since $\rmz_j$ is bounded away from zero for all $j\geq m+1$, the denominator of each factor is strictly non-zero at $\lambda=0$. It holds that $\ttP(0)=1$ and $\ttP(\lambda)=1+\rmO(\lambda)$ in a neighborhood of $\lambda=0$. 
\\
The asymptotic expansion of the $m-1$ bifurcating roots can be derived via the method of dominant balance. Suppose that $\lambda = \rmO(\epsilon^q)$ with $q>0$. If $q<2$, the right-hand side of~\eqref{eq-waystation-1} scales as $\rmO(\epsilon^{qm})$, which dominates the left-hand side scaling as $\rmO(\epsilon^{2m})$. Therefore, its leading-order coefficient must be zero, which contradicts $q<2$. Conversely, if $q>2$, the leading-order terms on both sides reduce to a trivial identity $\prod_{i=1}^m{2\epsilon_i^2}$ that is independent of $\lambda$. Therefore, it necessitates $q=2$ to construct a valid asymptotic expansion. Then, neglecting the higher-order terms $\rmO(\epsilon^3)$ on both sides yields a coupled leading-order approximation for $\lambda=\rmO(\epsilon^2)$:
\begin{align}\label{eq-waystation-coupled}
    \prod_{i=1}^m {\epsilon_i^2} 
    = \prod_{i=1}^m {\left( \epsilon_i^2-\lambda \right)}.
\end{align}
For the sake of contradiction, suppose that there exists a root $\lambda=-\rma+\rmj\rmb$ with $\rma>0$ and $\rma^2+\rmb^2>0$. Evaluating the squared complex modulus of each factor on the right-hand side yields 
$\abs*{\epsilon_i^2-\lambda}^2 
    = \epsilon_i^4 + 2\rma\epsilon_i^2 + \rma^2 + \rmb^2 > \epsilon_i^4$,
where $\abs*{\cdot}$ denotes the complex modulus. This implies that $\abs*{\epsilon_i^2-\lambda}>\epsilon_i^2$. Therefore,
$\prod_{i=1}^m {\abs*{\epsilon_i^2-\lambda}} > \prod_{i=1}^m {\epsilon_i^2}$. However, taking the complex modulus of both sides of~\eqref{eq-waystation-coupled} mandates that these two products must be equal, which yields a contradiction. Therefore, the $m-1$ bifurcating roots must lie in the RHP. This completes the proof.
\qed

%% file: proofs/cor-border-1.tex
Given that $\rmz_i=\epsilon$ for $i\in\{1,2,\ldots,m\}$, \eqref{eq-waystation-1} reduces to
\begin{align}\label{eq-power-m}
    \left( \lambda^2 + 2\epsilon\lambda + 2\epsilon^2 \right)^m 
    = \ttP(\lambda) \left( 2\epsilon^2 - 2\lambda \right)^m.
\end{align}
Note that $\ttP^{\frac{1}{m}}(\lambda)=\left(1+\rmO(\lambda)\right)^{\frac{1}{m}}=1+\rmO(\lambda)$ in a neighborhood of $\lambda=0$.
\\
By taking the $m$-th root of both sides of~\eqref{eq-power-m}, it unfolds into $m$ distinct complex branches. The simple root at the origin and the $m-1$ bifurcating roots can be captured one-to-one by these branches, which are reorganized as:
\begin{eqnarray}\label{eq-m-branch}
    \lambda^2 + 2\left( \epsilon+\omega_i\right)\lambda + 2\epsilon^2\left( 1-\omega_i \right) + \rmO(\lambda^2,\lambda\epsilon^2) = 0,
\end{eqnarray}
where $\omega_i\coloneqq e^{\rmj2\pi\left(i-1\right)/m}\in\mathbb{C}$ are the $m$-th roots of unity. 
\\
\noindent\textbf{Case 1: The simple root at the origin ($\boldsymbol{i=1}$).} \\
For $\omega_1=1$, direct substitution yields $\lambda_1=0$.
\\
\noindent\textbf{Case 2: The $\boldsymbol{m-1}$ bifurcating roots ($\boldsymbol{i\geq2}$).} \\
For $\omega_i\neq1$, suppose $\lambda=\rmO(\epsilon^q)$ for unknown $q>0$. It then yields that the linear term $2\omega_i\lambda = \rmO(\epsilon^q)$ dominates all other $\lambda$-dependent terms. According to the method of dominant balance, this dominant term must be balanced by the $\lambda$-independent term $2\epsilon^2\left( 1-\omega_i \right)$, which necessary yields $q=2$. Furthermore, neglecting the higher-order terms $\rmO(\lambda^2,\lambda\epsilon^2)$ yields the leading-order approximation for $\lambda=\rmO(\epsilon^2)$:
\begin{align}
    2\omega_i\lambda + 2\epsilon^2\left( 1-\omega_i \right) = 0.
\end{align}
Solving this linear equation yields the $m-1$ bifurcating roots:
\begin{equation}\begin{aligned}
    \lambda_i &= \frac{2\epsilon^2\left(\omega_i-1\right)}{2\omega_i} + \rmO(\epsilon^3) \\
    &= \epsilon^2\left( 1-e^{-\rmj2\pi\left(i-1\right)/m} \right) + \rmO(\epsilon^3).
\end{aligned}\end{equation}
This completes the proof.
\qed

%% file: proofs/cor-border-2.tex
Given that $\rmz_i=\epsilon_i\sim\epsilon$ for $i\in\{1,2,\ldots,m-s\}$ and $\rmz_i=0$ for $i\in\{m-s+1,\ldots,m\}$, \eqref{eq-waystation-1} can be reorganized as
\begin{align}\label{eq-waystation-2}
    \lambda^{2s}\prod_{i=1}^{m-s} {\left( \lambda^2 + 2\epsilon_i\lambda + 2\epsilon_i^2 \right)} 
    = \left(-2\lambda\right)^s\ttP(\lambda) \prod_{i=1}^{m-s} {\left( 2\epsilon_i^2-2\lambda \right)}.
\end{align}
By analogous reasoning, the $m-s$ bifurcating roots exhibit an asymptotic expansion $\lambda=\rmO(\epsilon^2)$. Then, the left-hand side of~\eqref{eq-waystation-2} scales as $\rmO(\epsilon^{2m+2s})$,
which dominates the right-hand side scaling as $\rmO(\epsilon^{2m})$.
Therefore, its leading-order coefficient must be zero. Consequently, in contrast to~\eqref{eq-waystation-coupled}, a decoupled leading-order approximation for $\lambda=\rmO(\epsilon^2)$ is obtained:
\begin{align}
    \epsilon_i^2-\lambda = 0,
\end{align}
which immediately yields the $m-s$ bifurcating roots:
\begin{align}
    \lambda_i = \epsilon_i^2 + \rmO(\epsilon^r),
    \quad i\in\{1,2,\ldots,m-s\}.
\end{align}
To determine the leading order $r\geq3$ of the higher-order terms $\rmO(\epsilon^r)$, assume $\lambda_i=\epsilon_i^2+\sigma_i\epsilon^r+\rmO(\epsilon^{r+1})$, where $\sigma_i\neq0$. Substituting $\lambda_i$ back into~\eqref{eq-waystation-2}, the right-hand side evaluates to
\begin{eqnarray}\begin{aligned}
    &\left(-2\lambda_i\right)^s \ttP(\lambda_i)
    \left( 2\epsilon_i^2 - 2\lambda \right)
    \prod_{j=1,j\neq i}^m {\left( 2\epsilon_j^2 - 2\lambda_i \right)} \\
    & = \rmO(\epsilon^{2s})\times\rmO(\epsilon^r)\times\rmO(\epsilon^{2\left(m-s-1\right)}) = \rmO(\epsilon^{2m+r-2}),
\end{aligned}\end{eqnarray}
whereas the left-hand side remains $\rmO(\epsilon^{2m+2s})$. Suppose $2m+r-2<2m+2s$. Since the right-hand side dominates the left-hand side, according to the method of dominant balance, the leading-order coefficient on the right-hand side must be zero ($\sigma_i=0$), which contradicts $\sigma_i\neq0$. Hence, it necessitates $2m+r-2=2m+2s$ to ensure $\sigma_i\neq0$, which yields $r=2s+2$. This completes the proof.
\qed

%% file: proofs/cor-border-3.tex
Given that $\epsilon_i=\hat{\epsilon}$ for $i\in\{1,2,\ldots,q\}$, suppose $\lambda = \hat{\epsilon}^2+\eta$ with $\eta = \rmO(\epsilon^{2s+2})$ and substitute this into~\eqref{eq-waystation-2}. At the leading order, the left-hand side evaluates to
\begin{align}\label{eq-waystation-3}
    \left( \hat{\epsilon}^2 \right)^{2s} \left( 2\hat{\epsilon}^2 \right)^q \prod_{j=q+1}^{m-s} {\left( 2\epsilon_j^2 \right)}
    = 2^{m-s} \hat{\epsilon}^{4s+2q} \prod_{j=q+1}^{m-s} {\epsilon_j^2},
\end{align}
whereas the right-hand side evaluates to
\begin{equation}\label{eq-waystation-4}\begin{aligned}
    &\left( -2\hat{\epsilon}^2 \right)^s \left( -2\eta \right)^q \prod_{j=q+1}^{m-s} {\left( 2\epsilon_j^2-2\hat{\epsilon}^2 \right)} \\
    &= (-1)^{s+q} 2^m \hat{\epsilon}^{2s} \eta^q \prod_{j=q+1}^{m-s} {\left( \epsilon_j^2-\hat{\epsilon}^2 \right)}.
\end{aligned}\end{equation}
Equating~\eqref{eq-waystation-3} and~\eqref{eq-waystation-4} yields the leading-order approximation for $\eta^q=\left(\rmO(\epsilon^{2s+2})\right)^q$:
\begin{align}\label{eq-eta-q}
    \eta^q = \frac{(-1)^{s+q}}{2^s} \hat{\epsilon}^{2s+2q} \prod_{j=q+1}^{m-s} {\frac{\epsilon_j^2}{\epsilon_j^2-\hat{\epsilon}^2}}.
\end{align}
The product term evaluates to $1$ when $q=m-s$. Taking the $q$-th root of~\eqref{eq-eta-q} yields the corresponding bifurcating roots given in~\eqref{eq-border-3}. This completes the proof.
\qed